\documentclass[11pt,a4paper]{article}
\usepackage[T1]{fontenc}
\usepackage{lmodern}
\usepackage[utf8]{inputenc}
\usepackage[english]{babel}
\usepackage[margin=28mm]{geometry}
\usepackage{amsmath,amssymb,amsthm,mathtools}
\usepackage[hidelinks]{hyperref}
\usepackage[expansion=false]{microtype}
\newcommand{\Der}{\operatorname{Der}}

\newcommand{\ad}{\mathrm{ad}}

\newcommand{\R}{\mathbb{R}}

\newcommand{\Id}{\operatorname{Id}}

\newcommand{\an}{\mathfrak{a}_n}
\newcommand{\Aff}{\operatorname{Aff}}

\newcommand{\so}{\mathfrak{so}}

\newcommand{\Ric}{\mathrm{Ric}}
\providecommand{\Hom}{\operatorname{Hom}}
\providecommand{\Sym}{\operatorname{Sym}}
\providecommand{\C}{\mathbb{C}}

\hypersetup{
	pdftitle={Pseudo-Riemannian Geometry of Affine Lie Groups: Flatness, VSI Metrics and Kundt Structures},
	pdfauthor={S. El Bourkadi and M. W. Mansouri}
}

\newtheorem{theorem}{Theorem}[section]
\newtheorem{pro}[theorem]{Proposition}
\newtheorem{Lem}[theorem]{Lemma}
\newtheorem{corollary}[theorem]{Corollary}
\theoremstyle{definition}
\newtheorem{Def}[theorem]{Definition}
\newtheorem{example}[theorem]{Example}
\theoremstyle{remark}
\newtheorem{remark}[theorem]{Remark}

\numberwithin{equation}{section}
\allowdisplaybreaks
\title{Pseudo-Riemannian Geometry of Affine Lie Groups:\\ Flatness, VSI Metrics and Kundt Structures}

\author{S. El Bourkadi and M. W. Mansouri\\Universit\'e Ibn Tofail\\ Facult\'e des Sciences. Laboratoire L.A.G.A\\ K\'enitra-Maroc\\e-mail: mansourimohammed.wadia@uit.ac.ma\\said.elbourkadi@uit.ac.ma}

\begin{document}
	\maketitle

	\begin{abstract}
		We investigate left-invariant pseudo-Riemannian metrics on affine Lie
		groups $\Aff(\R^n)$. For $n\geq2$, we prove that these groups admit no
		flat left-invariant metric in any signature, but carry non-flat neutral
		metrics with vanishing scalar polynomial curvature invariants (VSI).
		We characterize, up to automorphisms, the metrics admitting a derivation
		with nonzero scalar symmetric part and establish that the affine Lie
		bracket can belong to the orthogonal null cone only in neutral signature.
		In the Lorentzian setting, we classify the admissible Kundt hyperplanes
		and null directions and prove the non-existence of left-invariant VSI
		metrics, despite the existence of left-invariant Kundt structures.
	\end{abstract}

	
	\section{Introduction}
	Left-invariant pseudo-Riemannian geometry translates geometric questions
	into algebraic conditions on a Lie bracket and a non-degenerate symmetric
	bilinear form. In positive-definite signature, the vanishing of all
	scalar polynomial curvature invariants is equivalent to flatness, whereas
	in indefinite signature the two properties need not coincide. A natural
	question is whether the same Lie group can admit a VSI metric but no flat
	metric of any signature, and how the answer depends on the signature.
	We address this question for the full affine groups $\Aff(\R^n)$.
	
	The affine Lie algebra $\an=\mathfrak{gl}(n,\R)\ltimes\R^n$ is
	non-solvable for $n\geq2$, has an Abelian translation ideal and carries a
	natural associative product. The relation between flat pseudo-Riemannian
	structures and affine representations is developed in \cite{Baues2008};
	see also \cite{Burde2006} for the correspondence between flat torsion-free
	invariant connections and left-symmetric products. Flat cotangent
	constructions are studied in \cite{AubertMedina2003}.
	
	The classical affine group $\Aff(\R^n)$ also has a rich symplectic
	geometry. Bordemann, Medina and Ouadfel \cite{BordemannMedinaOuadfel1993}
	studied its left-invariant symplectic structures, including their
	exactness and associated Lagrangian foliations. Agaoka
	\cite{Agaoka2001} subsequently proved that the left-invariant
	symplectic structures on $\Aff(\R^n)$ form a single orbit under the
	adjoint action of the full affine group. Further developments involving
	momentum maps, symplectic reduction and the canonical affine structures
	of symplectic Lie groups were obtained by Medina \cite{Medina2015}.
	In particular, a left-invariant symplectic form $\omega$ determines a
	flat torsion-free left-invariant connection through the product
	\[
	\omega(x\cdot y,z)=-\omega(y,[x,z]).
	\]
	This canonical affine connection need not preserve $\omega$.
	
	In dimension six, Bouzour and Mansouri \cite{BouzourMansouri2020}
	classified the Lagrangian subalgebras and bi-Lagrangian decompositions
	of the symplectic affine Lie algebra $\mathfrak{aff}(2,\R)$ up to inner
	automorphisms, and computed the curvature of some of the associated
	structures. A bi-Lagrangian structure $(\omega,\mathfrak l_+,\mathfrak l_-)$
	determines a neutral para-K\"ahler metric $g(x,y)=\omega(x,Ky)$, where
	$K|_{\mathfrak l_+}=\Id$ and $K|_{\mathfrak l_-}=-\Id$.
	
	These developments motivate the study of left-invariant pseudo-Riemannian
	geometry in arbitrary signature, without requiring symplectic compatibility.
	Our flatness obstruction (Theorem~\ref{thm:nonexistence-flat-affine})
	in particular excludes flat left-invariant para-K\"ahler metrics for
	$n\geq2$, whenever such structures exist.
	
	The null-cone approach of Hervik \cite{Hervik2024,Hervik2024II} provides
	an algebraic method for constructing VSI metrics. In particular, the
	case $n=2$ is already covered by \cite[Section~5.3, Eq.~(17)]{Hervik2024}
	and \cite[Section~6.3, Table~4]{Hervik2024II}; we make the identification
	explicit in Remark~\ref{rem:hervik-affine2}. We extend the construction
	uniformly to arbitrary $n$.
	The four-dimensional Lorentzian VSI classification \cite{PPCM2002}
	was extended to arbitrary dimension by \cite[Theorem~1]{ColeyEtAl2004};
	see also \cite[Section~1]{CFHP2006} for the Kundt formulation and
	\cite{HerCol2011} for VSI metrics in general indefinite signature.
	The algebraic characterization of invariant Kundt structures through
	degenerate codimension-one subalgebras is developed in
	\cite{BoucettaMelianiZeghib2022}.
	
	Our main results, for $n\geq2$, can be summarized as follows.
	\begin{enumerate}
		\item \textbf{Flatness obstruction.} No left-invariant pseudo-Riemannian
		metric on $\Aff(\R^n)$ is flat, irrespective of its signature
		(Theorem~\ref{thm:nonexistence-flat-affine}). This is not a consequence
		of non-solvability alone: the related algebra with $n$ copies of the dual
		standard module admits a flat neutral metric
		(Proposition~\ref{prop:flat-dual-family}).
		\item \textbf{Neutral VSI metrics.} The natural grading of $\an$ yields
		a family of VSI metrics, all non-flat by the first result
		(Theorem~\ref{thm:affine-neutral-vsi} and
		Corollary~\ref{cor:nonflat-vsi}).
		\item \textbf{Rigidity of the conformal-derivation criterion.} All
		derivations of $\an$ are inner. Up to automorphisms, the grading
		construction exhausts the metrics admitting a derivation $D$ such that
		$D+D^{*g}=\lambda I$ with $\lambda\neq0$
		(Theorem~\ref{thm:conformal-classification}). Their signature is neutral.
		We describe the quotient by grading-preserving automorphisms in
		Theorem~\ref{thm:graded-moduli}. Independently of the conformal-derivation
		criterion, Corollary~\ref{cor:only-neutral-null-cone} shows that neutral
		signature is the only signature in which the affine bracket can lie in
		the orthogonal null cone.
		\item \textbf{Lorentzian obstruction and Kundt geometry.} Although
		left-invariant Lorentzian Kundt structures exist, we show that none of
		the left-invariant Lorentzian metrics is VSI
		(Theorem~\ref{thm:no-lorentz-vsi}). The proof uses the classification of
		Kundt hyperplanes and the transverse Riemannian curvature.
	\end{enumerate}
	Section~\ref{sec:algebra} establishes the algebraic preliminaries.
	Section~\ref{sec:flat} proves the flatness obstruction, with the more
	technical representation-theoretic cases in Appendix~\ref{app:flat}.
	Section~\ref{sec:neutral-vsi} treats neutral VSI metrics and the
	conformal-derivation criterion. Section~\ref{sec:kundt} classifies
	Kundt directions and excludes Lorentzian VSI metrics. Throughout,
	Lorentzian signature means $(N-1,1)$, where $N$ is the dimension of the
	underlying Lie algebra.
	
	\section{Affine Lie algebras}\label{sec:algebra}
	In this section, we recall some basic algebraic
	properties of affine Lie algebras and establish
	several results that will be used in the study of
	left-invariant pseudo-Riemannian metrics, VSI metrics, and  Kundt
	structures on affine Lie groups.
	
	For every integer $n\geq 1$, the affine group of $\R^n$, denoted by
	$\Aff(\R^n)$, is the group of all invertible affine transformations of $\R^n$. It can be identified with the
	semidirect product
	\[\Aff(\R^n)=GL(n,\mathbb{R})\ltimes\mathbb{R}^n,\]
	whose multiplication is given by 
	\[	(A,u)(B,v)=(AB,Av+u).\]	
	Throughout this paper, we denote its Lie algebra by
	$
	\an
	=\mathfrak{aff}(\mathbb{R}^n)
	=\mathfrak{gl}(n,\mathbb{R})\ltimes\mathbb{R}^n,
	$
	the Lie bracket is given by
	\begin{equation}\label{bracket}
		[(A,u),(B,v)]=([A,B],Av-Bu).
	\end{equation}
	In particular, $\dim\an=n(n+1)$.
	Although $\Aff(\R^n)$ is disconnected, left-invariant metrics and the
	local curvature properties studied here are determined by the scalar
	product and the Lie bracket at the identity. Thus the connectedness of
	the group plays no role in the arguments below.
	
	The affine Lie algebra admits the natural matrix
	realization
	\[
	\an\simeq
	\left\{
	\begin{pmatrix}
		A&u\\
		0&0
	\end{pmatrix}
	:A\in M_n(\R),\
	u\in\R^n
	\right\}.
	\]
	
	We shall identify the translation ideal
	$\{0\}\times\mathbb{R}^n$ with $V=\mathbb{R}^n$.
	
	\begin{pro}\label{prop:basic-properties}
		For every integer $n\geq2$, the affine Lie algebra
		$\mathfrak{a}_n$ satisfies the following properties:
		\begin{enumerate}
			\item Its center is trivial, $Z(\mathfrak{a}_n)=\{0\}$.			
			\item Its derived ideal $[\an,\an]
			=\mathfrak{sl}(n,\mathbb{R})\ltimes V$ is perfect.
			\item Its solvable radical is $\operatorname{Rad}(\mathfrak{a}_n)
			=\mathbb{R}I_n\ltimes V$ and its nilradical is $\operatorname{Nilrad}(\mathfrak{a}_n)=V$.			
		\end{enumerate}
	\end{pro}
	\begin{proof}
		If $(A,u)$ is central, its bracket with $(I_n,0)$ gives $u=0$, and its brackets with all translations give $A=0$. The derived ideal follows from $[\mathfrak{gl}(n,\R),\mathfrak{gl}(n,\R)]=\mathfrak{sl}(n,\R)$ and $[I_n,V]=V$. It is perfect because $\mathfrak{sl}(n,\R)$ is perfect and $[\mathfrak{sl}(n,\R),V]=V$. The ideal $\R I_n\ltimes V$ is solvable with semisimple quotient, hence is the radical. A nilpotent ideal containing $(\lambda I_n,u)$ with $\lambda\neq0$ would contain $V$ and would act on it by $\lambda I_n$, contradicting nilpotency. Thus the nilradical is $V$.
	\end{proof}
	Moreover, $\operatorname{tr}(\operatorname{ad}_{(A,u)})=\operatorname{tr}(A)$, since the adjoint matrix is block triangular with diagonal blocks $\operatorname{ad}_A$ and $A$. In particular, $\an$ is not unimodular.
	
	Set $\mathfrak{s}_n=\mathfrak{sl}(n,\mathbb{R})$,
	$t=(I_n,0)$ and $V=\mathbb{R}^n$.	For $n\geq2$, the Levi decomposition of
	$\an$ is given by
	\begin{equation}\label{eq:levi-decomposition}
		\mathfrak{a}_n
		=\mathfrak{s}_n\ltimes(\mathbb{R}t\ltimes V).
	\end{equation}
	
	The corresponding Lie brackets are
	\begin{equation}\label{eq:levi-brackets}
		\begin{cases}
			[X,Y]=XY-YX,\;
			[X,v]=Xv,\\
			[t,X]=0,\;
			[t,v]=v,\;
			[v,w]=0,
		\end{cases}
	\end{equation}
	for all $X,Y\in\mathfrak{s}_n$ and $v,w\in V$.
	
	In particular, the solvable radical of
	$\mathfrak{a}_n$ is the almost Abelian Lie algebra
	$
	\mathfrak{r}_n\simeq
	\mathbb{R}\ltimes_{I_n}\mathbb{R}^n.
	$
	Its dimension is $n+1$, whereas
	$
	\dim\mathfrak{s}_n=n^2-1.
	$
	
	\begin{pro}\label{prop:ideals}
		For every integer $n\geq2$, the only ideals of
		$\mathfrak{a}_n$ are
		\[
		\{0\},\qquad
		V,\qquad
		\mathbb{R}t\ltimes V,\qquad
		\mathfrak{s}_n\ltimes V,\qquad
		\mathfrak{a}_n.
		\]
	\end{pro}
	
	\begin{proof}
		Let $\mathfrak{i}$ be an ideal of $\mathfrak{a}_n$.
		Since $V$ is an irreducible
		$\mathfrak{gl}(n,\mathbb{R})$-module,
		the intersection $\mathfrak{i}\cap V$ is either
		$\{0\}$ or $V$.
		
		Suppose first that $\mathfrak{i}\cap V=\{0\}$.
		For every $(A,u)\in\mathfrak{i}$ and $v\in V$,
		we have
		\[
		[(A,u),(0,v)]=(0,Av)\in\mathfrak{i}\cap V.
		\]
		Thus $A=0$, which implies
		$\mathfrak{i}\subseteq V$ and hence
		$\mathfrak{i}=\{0\}$.
		
		Suppose now that $V\subseteq\mathfrak{i}$.
		Then $\mathfrak{i}/V$ is an ideal of
		\[
		\mathfrak{a}_n/V
		\simeq\mathfrak{gl}(n,\mathbb{R}).
		\]
		The only ideals of $\mathfrak{gl}(n,\mathbb{R})$
		are
		\[
		\{0\},\quad
		\mathbb{R}I_n,\quad
		\mathfrak{sl}(n,\mathbb{R}),\quad
		\mathfrak{gl}(n,\mathbb{R}).
		\]
		Taking their inverse images under the canonical
		projection gives the desired classification.
	\end{proof}
	
	\begin{corollary}\label{cor:ideal-properties}
		For every integer $n\geq2$, the following
		assertions hold:
		\begin{enumerate}
			\item $\mathfrak{a}_n$ is indecomposable.
			\item $V$ is its unique maximal Abelian ideal.
			\item The derived ideal
			$\mathfrak{s}_n\ltimes V$ is its unique
			codimension-one ideal.
			\item Every nonzero ideal of $\mathfrak{a}_n$
			contains $V$.
		\end{enumerate}
	\end{corollary}
	
	\begin{proof}
		All these assertions follow immediately from
		Proposition \ref{prop:ideals}.
		In particular, two nonzero ideals cannot have
		trivial intersection, which proves
		indecomposability.
	\end{proof}
	
	\subsection{A natural grading of affine Lie algebras}
	We now introduce a grading that will play a
	central role in the construction of
	left-invariant VSI metrics. Using the matrix realization of $\an$,
	we define
	\[
	\deg(E_{ij})=j-i,
	\qquad
	1\leq i\leq n,\quad 1\leq j\leq n+1.
	\]
	
	For every integer $k$, set
	\[
	\mathfrak{a}_n^k
	=
	\operatorname{span}
	\left\{
	E_{ij}:j-i=k,\ 1\leq i\leq n,\
	1\leq j\leq n+1
	\right\}.
	\]
	
	\begin{pro}\label{prop:grading}
		The affine Lie algebra $\mathfrak{a}_n$ admits
		the $\mathbb{Z}$-grading
		\begin{equation}\label{eq:grading}
			\mathfrak{a}_n
			=\bigoplus_{k=1-n}^{n}\mathfrak{a}_n^k,
		\end{equation}
		satisfying $[\mathfrak{a}_n^k,\mathfrak{a}_n^l]
		\subseteq\mathfrak{a}_n^{k+l}$.
		Moreover, the homogeneous components satisfy
		\begin{equation}\label{eq:grading-dimensions}
			\dim\mathfrak{a}_n^k
			=\dim\mathfrak{a}_n^{1-k}
			=n+1-k,
			\qquad 1\leq k\leq n.
		\end{equation}
	\end{pro}
	
	\begin{proof}
		The matrix commutator satisfies
		\[
		[E_{ij},E_{rs}]
		=\delta_{jr}E_{is}-\delta_{si}E_{rj}.
		\]
		Whenever the first term is nonzero, its degree is
		\[
		s-i=(j-i)+(s-r).
		\]
		The same degree is obtained for the second term
		whenever it is nonzero. This proves the grading
		property.
		
		For $1\leq k\leq n$, the homogeneous component
		$\mathfrak{a}_n^k$ has basis
		\[
		E_{1,1+k},\ldots,E_{n+1-k,n+1}.
		\]
		Hence
		\[
		\dim\mathfrak{a}_n^k=n+1-k.
		\]
		
		Similarly, $\mathfrak{a}_n^{1-k}$ has basis
		\[
		E_{k,1},E_{k+1,2},\ldots,E_{n,n+1-k}.
		\]
		Consequently,
		\[
		\dim\mathfrak{a}_n^{1-k}=n+1-k.
		\]
		This completes the proof.
	\end{proof}
	
	\begin{remark}\label{rem:neutral-metrics}
		The symmetry property
		\eqref{eq:grading-dimensions} makes it possible
		to pair each homogeneous component
		$\mathfrak{a}_n^k$ non-degenerately with
		$\mathfrak{a}_n^{1-k}$.
		
		This provides a natural family of symmetric
		bilinear forms of neutral signature
		\[
		\left(
		\frac{n(n+1)}{2},
		\frac{n(n+1)}{2}
		\right).
		\]
		As we shall see in a subsequent section,
		these metrics can be used to construct
		left-invariant VSI structures by means of
		the null-cone criterion.
	\end{remark}
	
	\subsection{Derivations and automorphisms}
	
	\begin{pro}\label{prop:complete-affine}
		For every $n\geq1$, the affine Lie algebra $\an$ is complete:
		\[
		Z(\an)=0,\qquad \Der(\an)=\ad(\an).
		\]
	\end{pro}
	\begin{proof}
		The center is zero by the bracket formula \eqref{bracket} (also for
		$n=1$). The nilradical $V$ is characteristic; for $n=1$ it is the
		one-dimensional derived ideal. Let $D\in\Der(\an)$, set $t=(I_n,0)$,
		and write $D|_V=B$ and $D(t)=(C,u)$. Applying $D$ to $[t,v]=v$
		gives $Bv=Cv+Bv$ for every $v\in V$, hence $C=0$.
		The inner derivation $\ad_{(0,-u)}$ takes $t$ to $(0,u)$ and vanishes
		on $V$. Subtracting it, we may suppose that $D(t)=0$ without changing $B$.
		Then $D$ commutes with $\ad_t$ and preserves its eigenspaces
		$\mathfrak{gl}(n,\R)$ and $V$. Applying the derivation identity to
		$[(A,0),(0,v)]=(0,Av)$ yields
		\[
		BAv=D(A)v+ABv,
		\]
		where $D(A)$ is identified with its matrix component. Consequently
		$D(A)=[B,A]$ and the normalized derivation is $\ad_{(B,0)}$.
		Restoring the subtracted inner derivation proves the assertion.
	\end{proof}
	
	\begin{pro}\label{prop:automorphisms-affine}
		Every automorphism of $\an$ is uniquely of the form
		\begin{equation}\label{eq:full-aut-affine}
			\Phi_{P,w}(A,u)=\bigl(PAP^{-1},\,Pu-PAP^{-1}w\bigr),
			\qquad P\in GL(n,\R),\quad w\in V.
		\end{equation}
	\end{pro}
	\begin{proof}
		An automorphism $\Phi$ preserves $V$, so it restricts to some
		$P\in GL(V)$. Write $\Phi(A,0)=(F(A),f(A))$.
		Preservation of $[(A,0),(0,v)]=(0,Av)$ gives
		$PAv=F(A)Pv$, hence $F(A)=PAP^{-1}$. Write $\Phi(t)=(I_n,-w)$.
		The identity $[t,(A,0)]=0$ implies
		$0=f(A)+PAP^{-1}w$. This proves the formula and uniqueness.
		Conversely, each map in \eqref{eq:full-aut-affine} is an automorphism:
		it is the adjoint action of the affine transformation $(P,w)$,
		as follows directly from the group multiplication.
	\end{proof}

	\section{Non-existence of flat pseudo-Riemannian metrics on affine Lie groups}
	\label{sec:flat}
	
	\begin{theorem}\label{thm:nonexistence-flat-affine}
		For every integer $n\geq 2$, the affine Lie group $\Aff(\R^n)$ admits no
		flat left-invariant pseudo-Riemannian metric, whatever its signature.
	\end{theorem}
	
	In definite signature, the obstruction follows directly from Milnor's
	characterization of flat Riemannian Lie algebras \cite{Milnor1976}:
	such algebras are unimodular, whereas
	$\operatorname{tr}(\ad_{(I_n,0)})=n\neq0$.
	Negative-definite metrics reduce to positive-definite ones by a change
	of sign. The substantial content of Theorem~\ref{thm:nonexistence-flat-affine}
	therefore concerns indefinite signatures.
	
	It is worth distinguishing metric flatness from affine flatness.
	The associative product
	\[
	(A,u)\cdot(B,v)=(AB,Av)
	\]
	has commutator \eqref{bracket} and defines a flat torsion-free
	left-invariant connection. Its left multiplication representation,
	restricted to $\mathfrak{sl}(n,\R)$, consists of $n+1$ copies of the
	standard module. However, this particular product cannot be the
	Levi-Civita product of a non-degenerate symmetric bilinear form,
	because $L_{(I_n,0)}=I_{\an}$ is not skew-adjoint for any such form.
	The theorem excludes metric compatibility for every flat torsion-free
	left-invariant connection, not just for this natural product.
	
	\paragraph{Overview of the proof.}
	A flat metric turns the identity of $\an$ into a bijective $1$-cocycle with
	values in an orthogonal module $E$ (Proposition~\ref{prop:cocycle}). Removing
	the $\mathfrak{sl}_n$-part of the cocycle by Whitehead's lemma leaves an affine
	action of $\an^{\C}$ on $E$ with an open orbit (Section~\ref{ssec:reduction}).
	Four elementary obstructions to this picture are collected in
	Lemma~\ref{lem:obstructions}. The representation theory of $\mathfrak{sl}_n$
	then restricts $E$ to a short list (Section~\ref{ssec:modules}), and each
	module of the list is excluded by one of the obstructions
	(Table~\ref{tab:cases}, Section~\ref{ssec:easy} and Appendix~\ref{app:flat}).
	
	\medskip
	\noindent\textbf{Notation (valid in this section and Appendix~\ref{app:flat}).}
	$\mathfrak{s}=\mathfrak{sl}(n,\C)$, $S=\C^n$, $t=(I_n,0)$, so that
	\[
	\an^{\C}=(\mathfrak{s}\oplus\C t)\ltimes S,\qquad
	[t,X]=0,\quad [t,v]=v,\quad [X,v]=Xv .
	\]
	We write $W=\Lambda^2S$, $\Sigma=\Sym^2S$, $H=S\oplus S^*$, and
	$\Hom_{\mathfrak{s}}$ for $\mathfrak{s}$-equivariant maps. For a module $E$,
	$E^{\mathfrak{s}}$ is the space of $\mathfrak{s}$-invariants.
	In the representation-theoretic proof, $B$ denotes the invariant symmetric form on the orthogonal
	module $E$; the symbols $S,W,H$ in this representation-theoretic
	argument are local to this section and Appendix~\ref{app:flat}.
	
	\subsection{Reduction to orthogonal modules}\label{ssec:reduction}
	
	\begin{pro}\label{prop:cocycle}
		Assume that $\an$ carries a flat metric $\langle\cdot,\cdot\rangle$, and let
		$L_xy=\nabla_xy$ be its Levi-Civita product. Put
		$E=\an^{\C}$, let $B$ be the complex bilinear extension of the metric,
		$\rho=L^{\C}$ and $b=\mathrm{Id}_E$. Then
		\begin{enumerate}
			\item $\rho:\an^{\C}\to\so(E,B)$ is a representation;
			\item $b:\an^{\C}\to E$ is a bijective $1$-cocycle:
			$b([x,y])=\rho(x)b(y)-\rho(y)b(x)$;
			\item $\dim E=n(n+1)$.
		\end{enumerate}
	\end{pro}
	\begin{proof}
		Flatness means $[L_x,L_y]=L_{[x,y]}$, metric compatibility means that
		each $L_x$ is skew-symmetric, and torsion-freeness reads
		$L_xy-L_yx=[x,y]$, which is the cocycle identity for $b=\mathrm{Id}$.
	\end{proof}
	
	\begin{Lem}\label{lem:normal-form}
		There exists $p\in E$ such that, setting $c(x)=b(x)-\rho(x)p$,
		\begin{enumerate}
			\item $c$ is a $1$-cocycle and $c|_{\mathfrak{s}}=0$;
			\item $c(t)\in E^{\mathfrak{s}}$, \ $c|_S\in\Hom_{\mathfrak{s}}(S,E)$ and
			$\rho|_S\in\Hom_{\mathfrak{s}}(S,\so(E,B))$;
			\item $b(X)=\rho(X)p$ for $X\in\mathfrak{s}$, and
			$b(x)=\rho(x)p+c(x)$ for all $x$;
			\item $K_x(q)=\rho(x)q+c(x)$ is an affine action of $\an^{\C}$ on $E$
			with $K_x(p)=b(x)$.
		\end{enumerate}
	\end{Lem}
	\begin{proof}
		By Whitehead's first lemma $H^1(\mathfrak{s},E)=0$, so $b|_{\mathfrak{s}}$
		is a coboundary: $b(X)=\rho(X)p$ for some $p$. Then $c$ is a cocycle
		vanishing on $\mathfrak{s}$. For $X\in\mathfrak{s}$ and $v\in S$, the
		cocycle identity gives $c(Xv)=\rho(X)c(v)$ and $\rho(X)c(t)=c([X,t])=0$,
		while $[\rho(X),\rho(v)]=\rho(Xv)$ because $\rho$ is a representation.
		Item~4 is the usual affine action defined by a cocycle.
	\end{proof}
	
	\begin{Lem}[Four obstructions]\label{lem:obstructions}
		With the notation above:
		\begin{enumerate}
			\item[(a)] $c\neq0$. Hence $E^{\mathfrak{s}}=0$ and
			$\Hom_{\mathfrak{s}}(S,E)=0$ cannot hold simultaneously.
			\item[(b)] $\rho(X)p\neq0$ for every nonzero $X\in\mathfrak{s}$. In
			particular, no nonzero $X\in\mathfrak{s}$ fixes $p$, and
			$\dim E-\dim E^{\mathfrak{s}}\geq n^2-1$.
			\item[(c)] $\Hom_{\mathfrak{s}}(S,E)$ and
			$\Hom_{\mathfrak{s}}(S,\so(E,B))$ are not both zero.
			\item[(d)] Every polynomial $F$ on $E$ which is invariant under the
			affine action $K$ is constant.
		\end{enumerate}
	\end{Lem}
	\begin{proof}
		(a) If $c=0$ then $b(x)=\rho(x)p$, so $B(b(x),p)=B(\rho(x)p,p)=0$ for all
		$x$ by skew-symmetry. Since $b$ is onto, $p=0$ and $b=0$, absurd. For the
		second claim: if $E^{\mathfrak{s}}=0$ and $\Hom_{\mathfrak{s}}(S,E)=0$,
		Lemma~\ref{lem:normal-form}(2) forces $c(t)=0$ and $c|_S=0$, so $c=0$.
		
		(b) This is the injectivity of $b|_{\mathfrak{s}}$. Since $\mathfrak{s}$
		acts trivially on $E^{\mathfrak{s}}$, the image of
		$X\mapsto\rho(X)p$ lies in a complement of $E^{\mathfrak{s}}$.
		
		(c) Otherwise $c|_S=0$ and $\rho|_S=0$, hence $b(v)=c(v)+\rho(v)p=0$ for
		$v\in S$, contradicting injectivity.
		
		(d) $F$ invariant means $dF_q(K_x(q))=0$ for all $x$ and $q$. At $q=p$ the
		vectors $K_x(p)=b(x)$ span $E$, so $dF_p=0$; the same holds on the
		Zariski-open set where the $K_x(q)$ span $E$, which contains $p$. Thus
		$F$ is constant on a non-empty open set, hence constant.
	\end{proof}
	
	\paragraph{Central characters.}
	The center $Z\simeq\mu_n$ of $SL(n,\C)$ acts on each irreducible
	$\mathfrak{s}$-module $V$ by a character $\zeta\mapsto\zeta^{a}$; we call
	$a\in\mathbb{Z}/n\mathbb{Z}$ the \emph{charge} of $V$. Charges add under
	tensor products, change sign under duality, and
	\begin{gather*}
		\text{charge}(S)=1,\quad \text{charge}(S^*)=-1,\quad \text{charge}(\Lambda^kS)=k,\\
		\text{charge}(\Sym^2S)=2,\quad \text{charge}(\mathfrak{s})=\text{charge}(\C)=0 .
	\end{gather*}
	For a module $E$ let $Q(E)\subset\mathbb{Z}/n\mathbb{Z}$ be the set of charges of
	its irreducible constituents.
	
	\begin{Lem}[Charge criterion]\label{lem:charges}
		If $1\notin Q(E)$ and $1\notin Q(E)+Q(E)$, then
		$\Hom_{\mathfrak{s}}(S,E)=0$ and $\Hom_{\mathfrak{s}}(S,\so(E,B))=0$; this
		contradicts Lemma~\ref{lem:obstructions}(c).
	\end{Lem}
	\begin{proof}
		A nonzero element of $\Hom_{\mathfrak{s}}(S,E)$ forces $S\subset E$, hence
		$1\in Q(E)$. Likewise, $\so(E,B)\subset E\otimes E$, so
		$\Hom_{\mathfrak{s}}(S,\so(E,B))\neq0$ forces $1\in Q(E)+Q(E)$.
	\end{proof}
	
	\subsection{The modules that can occur}\label{ssec:modules}
	
	Put $N=n(n+1)=\dim E$. For $i\leq j$, Weyl's dimension formula (see \cite{FultonHarris1991}) gives
	\begin{equation}\label{eq:dim-two-weights}
		\dim V(\omega_i+\omega_j)=\frac{j-i+1}{n+1}\binom{n+1}{i}\binom{n+1}{j+1}.
	\end{equation}
	Indeed, in type $A_{n-1}$, writing $\lambda=\sum_{k=1}^{n-1}a_k\omega_k$,
	Weyl's product formula reads
	\[
	\dim V(\lambda)=\prod_{1\leq u<v\leq n}
	\frac{v-u+\sum_{k=u}^{v-1}a_k}{v-u}.
	\]
	Every factor is nondecreasing in the $a_k$. In the sequel, comparison of
	weights means coefficientwise comparison in the fundamental-weight basis.
	
	\begin{Lem}\label{lem:small-modules}
		Let $n\geq3$ and let $E$ be an orthogonal $\mathfrak{s}$-module of
		dimension $N$. Every irreducible constituent of $E$ is one of
		\[
		\C,\quad S,\quad S^*,\quad W,\quad W^*,\quad \Sigma,\quad \Sigma^*,\quad
		\mathfrak{s},
		\]
		or one of the exceptional modules $V(2\omega_2)$ ($n=4$, dimension $20$),
		$\Lambda^3S$ ($n=6$, dimension $20$), $\Lambda^4S$ ($n=8$, dimension $70$).
		Non-self-dual constituents occur together with their duals, with the same
		multiplicity; symplectic constituents occur with even multiplicity. (Of the
		modules above, only $\Lambda^3\C^6$ is symplectic.)
	\end{Lem}
	\begin{proof}
		\emph{Step 0.} If a constituent $V$ is not self-dual, the invariant form
		pairs the $V$-isotypic part with the $V^*$-isotypic part, so
		$2\dim V\leq N$. If $V$ is self-dual, $\dim V\leq N$.
		More explicitly, for an isotypic component $V\otimes M$, Schur's lemma
		expresses an invariant form as the tensor product of an invariant form
		on $V$ and a form on the multiplicity space $M$. If the former is
		alternating, the latter must be non-degenerate alternating as well,
		so $\dim M$ is even. For a non-self-dual pair the invariant form gives
		a perfect pairing of the two multiplicity spaces.
		
		\emph{Step 1: $n\geq5$, weights of height $\geq2$.}
		Let $\lambda=\sum a_k\omega_k$ with $\sum a_k\geq2$, and assume that
		$\lambda\notin\{2\omega_1,\,2\omega_{n-1},\,\omega_1+\omega_{n-1}\}$
		(the weights of $\Sigma,\Sigma^*,\mathfrak{s}$).
		\begin{itemize}
			\item Suppose some $a_k\neq0$ with $2\leq k\leq n-2$. Then
			$\lambda\geq\omega_i+\omega_j$ for a pair $i\leq j$ containing $k$.
			If $2\leq i\leq j\leq n-2$, then by \eqref{eq:dim-two-weights}
			$\dim V(\omega_i+\omega_j)\geq\binom{n+1}{2}^2/(n+1)=n^2(n+1)/4>N$.
			If $i=1$ and $2\leq j\leq n-2$, then
			$\dim V(\omega_1+\omega_j)=j\binom{n+1}{j+1}\geq j\binom{n+1}{2}>N$
			(for $j=2$ use $\binom{n+1}{3}>\binom{n+1}{2}$). The pairs
			$(i,n-1)$ are dual to $(1,n-i)$.
			\item Otherwise $\lambda=a\omega_1+b\omega_{n-1}$ with $a+b\geq3$, so
			$\lambda$ dominates $3\omega_1$, $3\omega_{n-1}$, $2\omega_1+\omega_{n-1}$ or
			$\omega_1+2\omega_{n-1}$, of dimensions $\binom{n+2}{3}$ (twice) and
			$\tfrac12n(n+2)(n-1)$ (twice), all larger than $N$ for $n\geq5$.
		\end{itemize}
		In all cases $\dim V(\lambda)>N$, so $V(\lambda)$ cannot occur.
		
		\emph{Step 2: fundamental weights.} $V(\omega_i)=\Lambda^iS$ has dimension
		$\binom ni$. For $3\leq i\leq n-3$, binomial unimodality gives
		$\binom ni\geq\binom n3$. If $i\neq n/2$, then $n\geq7$ and
		$\binom n3>N/2$ is equivalent to $(n-1)(n-2)>3(n+1)$, valid for
		$n\geq7$. If $i=n/2$ and $n\geq10$, the stronger inequality
		$\binom n3>N$ follows from $(n-1)(n-2)>6(n+1)$.
		The only remaining middle exterior powers are those for $n=6,8$,
		of dimensions $20$ and $70$, respectively. The
		invariant form on $\Lambda^{n/2}\C^n$ is $(a,b)\mapsto a\wedge b$, which is
		alternating for $n=6$ and symmetric for $n=8$.
		
		\emph{Step 3: $n=3,4$.} For $n=3$, Weyl's formula is
		$\dim V(a\omega_1+b\omega_2)=(a+1)(b+1)(a+b+2)/2$.
		The self-dual weights have $a=b$; only $a=0,1$ give dimension at most $12$.
		For non-self-dual weights the bound is $6$, which allows only
		$(a,b)=(1,0),(0,1),(2,0),(0,2)$. Thus the constituents are
		$\C,S,S^*,\Sigma,\Sigma^*,\mathfrak{s}$ (note $W\simeq S^*$).
		For $n=4$, the corresponding formula is
		\[
		\dim V(a\omega_1+b\omega_2+c\omega_3)
		=\frac{(a+1)(b+1)(c+1)(a+b+2)(b+c+2)(a+b+c+3)}{12}.
		\]
		The following table lists the admissible weights and a set of minimal
		exclusions (weights exchanged by duality are grouped together).
		\begin{center}
			\renewcommand{\arraystretch}{1.1}
			\begin{tabular}{@{}lrl@{}}
				\hline
				$(a,b,c)$ & Dimension & Status\\
				\hline
				$(0,0,0)$ & 1 & self-dual, admissible\\
				$(1,0,0),(0,0,1)$ & 4 & dual pair, admissible\\
				$(0,1,0)$ & 6 & self-dual, admissible\\
				$(2,0,0),(0,0,2)$ & 10 & dual pair, admissible\\
				$(1,0,1)$ & 15 & self-dual, admissible\\
				$(0,2,0)$ & 20 & self-dual, admissible\\
				\hline
				$(3,0,0),(0,0,3)$ & 20 & non-self-dual, excluded\\
				$(1,1,0),(0,1,1)$ & 20 & non-self-dual, excluded\\
				$(0,3,0)$ & 50 & excluded\\
				$(1,1,1)$ & 64 & excluded\\
				$(2,0,2)$ & 84 & excluded\\
				\hline
			\end{tabular}
		\end{center}
		For self-dual weights ($a=c$), the last three exclusions and
		monotonicity give exactly the self-dual entries in the table.
		For non-self-dual weights, the bound is $10$: $a\geq3$ or $c\geq3$,
		$b\geq2$, $b\geq1$ with $a+c\geq1$, and $a,c\geq1$ all violate it.
		This leaves only the indicated dual pairs, proving exhaustiveness.
		Here $W=\Lambda^2S$ and $V(2\omega_2)$ are orthogonal; the latter is
		the traceless symmetric square of the six-dimensional orthogonal module $W$.
	\end{proof}
	
	\begin{corollary}\label{cor:list}
		The orthogonal $\mathfrak{s}$-modules of dimension $N$ are the following
		(with $k,l,m,r\geq0$).
		\begin{itemize}
			\item $n\geq5$: $\ H^{\oplus k}\oplus\C^r$; $\ \mathfrak{s}\oplus\C^{n+1}$;
			$\ \Sigma\oplus\Sigma^*$; $\ W\oplus W^*\oplus\C^{2n}$;
			$\ W\oplus W^*\oplus S\oplus S^*$; and, for $n=6$ resp.\ $n=8$,
			$(\Lambda^3S)^{\oplus2}\oplus\C^2$ resp.\ $\Lambda^4S\oplus\C^2$.
			\item $n=4$: $\ \Sigma\oplus\Sigma^*$; $\ \mathfrak{s}\oplus\C^5$;
			$\ V(2\omega_2)$; $\ H^{\oplus k}\oplus W^{\oplus m}\oplus\C^r$ with
			$8k+6m+r=20$.
			\item $n=3$: $\ \Sigma\oplus\Sigma^*$; $\ \mathfrak{s}\oplus\C^4$;
			$\ H^{\oplus k}\oplus\C^r$ with $6k+r=12$.
		\end{itemize}
	\end{corollary}
	\begin{proof}
		By Lemma~\ref{lem:small-modules}, for $n\geq5$ the ordinary blocks have
		dimensions $1$, $2n$, $n(n-1)$, $n(n+1)$ and $n^2-1$, corresponding
		to $\C$, $H$, $W\oplus W^*$, $\Sigma\oplus\Sigma^*$ and $\mathfrak{s}$.
		The symmetric-square pair exhausts $N$. An adjoint block leaves
		$n+1<2n$ dimensions, so only trivial summands can accompany it.
		Two exterior-square pairs exceed $N$, since $2n(n-1)>n(n+1)$
		for $n\geq5$. A single pair leaves $2n$ dimensions, filled either
		by one $H$ or by trivial summands. If none of these three kinds of
		blocks occurs, only $H$ and trivial summands remain. In the exceptional
		cases $n=6,8$, the minimal orthogonal exceptional block has dimension
		$40$ or $70$, respectively (the former requires two copies); the
		remainder is exactly two-dimensional in both cases.
		
		For $n=4$, the symmetric-square pair and $V(2\omega_2)$ each have
		dimension $20$; the adjoint block leaves five dimensions, fewer than
		$\dim W=6$ and $\dim H=8$. Otherwise the dimension equation is
		$8k+6m+r=20$. For $n=3$, the exterior-square pair is just $H$,
		the symmetric-square pair fills dimension $12$, and the adjoint block
		leaves four dimensions, fewer than $\dim H=6$. This gives the stated list.
	\end{proof}
	
	\subsection{Cases closed by the general obstructions}\label{ssec:easy}
	
	\begin{Lem}[Standard and trivial constituents]\label{lem:standard}
		Let $n\geq3$ and $E=H^{\oplus k}\oplus\C^r$ with $k\leq n-2$. Then some
		nonzero $X\in\mathfrak{s}$ fixes $p$, contradicting
		Lemma~\ref{lem:obstructions}(b).
	\end{Lem}
	\begin{proof}
		Write $p=(u_1,\dots,u_k,\alpha_1,\dots,\alpha_k,z)$ with $u_i\in S$,
		$\alpha_i\in S^*$, $z\in\C^r$, and put $U=\operatorname{span}(u_i)$,
		$K=\bigcap_i\ker\alpha_i$. Every $X\in\mathfrak{gl}(S)$ with $X|_U=0$ and
		$\operatorname{Im}X\subset K$ satisfies $Xu_i=0$ and $\alpha_i\circ X=0$,
		hence fixes $p$. These $X$ form a space of dimension
		$(n-\dim U)\dim K\geq(n-k)^2$; the trace-zero ones have dimension at least
		$(n-k)^2-1>0$.
	\end{proof}
	
	\begin{Lem}[The exceptional block for $n=5$]\label{lem:n5}
		Let $n=5$ and suppose that $E$ contains $W$ and $W^*$ with multiplicity one.
		Then the component $W\to W^*$ of every $\rho(v)$, $v\in S$, vanishes.
	\end{Lem}
	\begin{proof}
		Fix a volume form $\Omega$ on $S$, so that $W^*\simeq\Lambda^3S$ and
		$B(a,\eta)=\Omega(a\wedge\eta)$ for $a\in W$, $\eta\in W^*$. By Pieri's
		rule $\Hom_{\mathfrak{s}}(S\otimes W,W^*)$ is spanned by the wedge product,
		so this component is $a\mapsto\kappa\,v\wedge a$ for some $\kappa\in\C$.
		Skew-symmetry of $\rho(v)$ gives, for $a,a'\in W$,
		\[
		0=B(\kappa v\wedge a,a')+B(a,\kappa v\wedge a')=2\kappa\,\Omega(v\wedge a\wedge a'),
		\]
		because $2$-forms commute. Since $\Omega(v\wedge a\wedge a')\neq0$ for some
		choice of $a,a'$, we get $\kappa=0$.
	\end{proof}
	
	Table~\ref{tab:cases} summarizes how every module of
	Corollary~\ref{cor:list} is excluded. Charges are taken modulo $n$.
	
	\begin{table}[ht]
		\centering
		\renewcommand{\arraystretch}{1.25}
		\begin{tabular}{@{}l l p{6.2cm}@{}}
			\hline
			$n$ & $E$ & Argument\\
			\hline
			$\geq3$ & $H^{\oplus k}\oplus\C^r$, $k\leq n-2$ & Lemma~\ref{lem:standard}\\
			$\geq3$ & $\mathfrak{s}\oplus\C^{n+1}$ & $Q=\{0\}$: Lemma~\ref{lem:charges}\\
			$\geq3$ & $\Sigma\oplus\Sigma^*$ & $E^{\mathfrak{s}}=0$ and $S\not\simeq\Sigma,\Sigma^*$ (dimensions): Lemma~\ref{lem:obstructions}(a)\\
			$\geq6$ & $W\oplus W^*\oplus\C^{2n}$ & $Q+Q\subset\{0,\pm2,\pm4\}\not\ni1$: Lemma~\ref{lem:charges}\\
			$5$ & $W\oplus W^*\oplus\C^{10}$ & $1\notin Q$; $1\in Q+Q$ only through $-4$, i.e.\ the block of Lemma~\ref{lem:n5}, which vanishes; then Lemma~\ref{lem:obstructions}(c)\\
			$6,8$ & $(\Lambda^3S)^{2}\oplus\C^2$, $\Lambda^4S\oplus\C^2$ & $Q=\{0,3\}$ resp.\ $\{0,4\}$, $Q+Q=Q$: Lemma~\ref{lem:charges}\\
			$4$ & $V(2\omega_2)$ & $Q=\{0\}$: Lemma~\ref{lem:charges}\\
			$4$ & $W^{\oplus m}\oplus\C^r$ ($k=0$) & $Q\subset\{0,2\}$, $Q+Q\subset\{0,2\}$: Lemma~\ref{lem:charges}\\
			$4$ & $H^{\oplus k}\oplus\C^r$ ($m=0$, $k\leq2$) & Lemma~\ref{lem:standard}\\
			$4$ & $H\oplus W\oplus\C^6$ & $\dim E/E^{\mathfrak{s}}=14<15$: Lemma~\ref{lem:obstructions}(b)\\
			$\geq4$ & $S\oplus S^*\oplus Y$ (see below) & Proposition~\ref{prop:key}\\
			$3$ & $(S\otimes M)\oplus(S^*\otimes M^*)$ & Proposition~\ref{prop:n3}\\
			$2$ & $(S\otimes M)\oplus T$ & Proposition~\ref{prop:n2} (the other modules are excluded by Lemma~\ref{lem:charges})\\
			\hline
		\end{tabular}
		\caption{Exclusion of the possible modules $E$.}\label{tab:cases}
	\end{table}
	
	For clarity, the multiplicity bounds exhaust the entries of the table:
	for $n\geq5$, $2nk\leq n(n+1)$ implies
	$k\leq\lfloor(n+1)/2\rfloor\leq n-2$.
	For $n=4$, $8k+6m+r=20$ gives $k\leq2$; if both $k,m$ are positive,
	then $k=1$ and $m=1$ or $2$. The former has six trivial summands;
	the latter has none and is precisely the mixed configuration of
	Proposition~\ref{prop:key}. If one multiplicity vanishes, the corresponding
	pure-block row of the table applies.
	
	For $n=3$, the cases $\mathfrak{s}\oplus\C^4$, $\Sigma\oplus\Sigma^*$,
	$\C^{12}$ and $H\oplus\C^6$ ($k=1\leq n-2$) are in the first rows of the table;
	the remaining module is $H^{\oplus2}=(S\otimes M)\oplus(S^*\otimes M^*)$ with
	$\dim M=2$.
	
	\subsection*{End of the proof of Theorem~\ref{thm:nonexistence-flat-affine}}
	By Proposition~\ref{prop:cocycle} and Lemma~\ref{lem:normal-form}, a flat
	metric on $\Aff(\R^n)$, $n\geq2$, would produce an orthogonal
	$\mathfrak{s}$-module $E$ of dimension $n(n+1)$ with the structure
	$(p,c,\rho,b)$. Corollary~\ref{cor:list}, Table~\ref{tab:cases} and
	Propositions~\ref{prop:key}, \ref{prop:n3}, \ref{prop:n2} show that no such
	module exists. \qed
	
	\subsection*{The exceptional case $n=1$}
	The restriction $n\geq2$ is essential. The two-dimensional algebra
	$\mathfrak{aff}(\R)=\operatorname{span}(e_1,e_2)$, $[e_1,e_2]=e_2$, carries the
	Lorentzian metric $\langle e_1,e_1\rangle=\langle e_2,e_2\rangle=0$,
	$\langle e_1,e_2\rangle=1$, whose Levi-Civita product is
	$e_1\cdot e_1=-e_1$, $e_1\cdot e_2=e_2$, $e_2\cdot e_1=e_2\cdot e_2=0$.
	This metric is flat.
	
	\subsection{A related family of flat non-solvable Lie algebras}
	
	The obstruction in Theorem~\ref{thm:nonexistence-flat-affine} is not
	merely a consequence of non-solvability. To make this contrast explicit,
	let $V=\R^n$ and consider
	\[
	\mathfrak g_{n,m}=\mathfrak{gl}(n,\R)\ltimes (V^*)^{\oplus m},
	\qquad m\geq1,
	\]
	where each copy of $V^*$ carries the dual standard action. Identifying
	$(V^*)^{\oplus m}$ with $m\times n$ matrices, the action is $\rho(A)U=-UA$.
	
	\begin{pro}\label{prop:flat-dual-family}
		For $n\geq2$, the Lie algebra $\mathfrak g_{n,1}$ admits no flat
		pseudo-Riemannian scalar product, whereas $\mathfrak g_{n,n}$ admits a
		flat neutral scalar product of signature $(n^2,n^2)$.
		In particular, there are non-solvable flat neutral Lie algebras of
		dimension $2n^2$ for every $n\geq2$.
	\end{pro}
	\begin{proof}
		The map $(A,u)\mapsto(-A^T,u^T)$ is a Lie algebra isomorphism from
		$\an$ onto $\mathfrak g_{n,1}$, as is verified by the standard and dual
		actions. The first assertion follows from
		Theorem~\ref{thm:nonexistence-flat-affine}.
		
		For $m=n$, write $\mathfrak g_{n,n}=\mathfrak{gl}(n,\R)\ltimes M_n(\R)$.
		The Lie bracket is
		\[
		[(A,U),(B,V)]=([A,B],UB-VA).
		\]
		The algebra is non-solvable since its Levi factor is $\mathfrak{sl}(n,\R)$.
		Define
		\[
		g((A,U),(B,V))=\operatorname{tr}(AV+BU).
		\]
		The trace pairing between the two summands is non-degenerate, and both
		summands are totally isotropic, so $g$ has signature $(n^2,n^2)$.
		Its Levi-Civita product is
		\[
		(A,U)\cdot(B,V)=(AB,-VA).
		\]
		Indeed, its commutator is the given Lie bracket, and for $x=(A,U)$,
		$y=(B,V)$, $z=(C,W)$, cyclicity of the trace gives
		\[
		g(x\cdot y,z)+g(y,x\cdot z)
		=\operatorname{tr}(ABW-CVA-BWA+ACV)=0.
		\]
		Thus the product is torsion-free and metric-compatible. Finally,
		\[
		[L_x,L_y]z=([A,B]C,-W[A,B])=L_{[x,y]}z,
		\]
		which proves flatness.
	\end{proof}
	
	\begin{remark}
		The flat example for $n=2$ has dimension eight and signature $(4,4)$.
		The general construction is the flat cotangent construction associated
		with the associative left-symmetric product $A\cdot B=AB$ on
		$\mathfrak{gl}(n,\R)$. More precisely, under the trace identification
		$U\mapsto (B\mapsto\operatorname{tr}(UB))$, the contragredient of left
		multiplication $B\mapsto AB$ is $U\mapsto-UA$. This is exactly the
		classical cotangent construction (zero auxiliary product and zero
		cocycle) of \cite[Proposition~2.1 and Definition~2.1]{AubertMedina2003}.
		Its role here is to exhibit explicitly the contrast between one copy and
		$n$ copies of the dual standard representation, not to claim a new
		cotangent construction.
	\end{remark}
	
	\begin{pro}[A partial restriction on the number of copies]\label{prop:partial-flat-copies}
		Let $n,m\geq1$ and put $U=(V^*)^{\oplus m}$. If a flat
		pseudo-Riemannian scalar product on $\mathfrak g_{n,m}$ has Levi-Civita
		product satisfying $L_u=0$ for every $u\in U$, then $m\leq n$.
		In particular, among $m\geq n$, such a metric exists precisely for $m=n$.
	\end{pro}
	\begin{proof}
		Set $t=(I_n,0)$. Torsion-freeness gives
		$L_tu=[t,u]=-u$ for every $u\in U$. Since $L_t$ is skew-adjoint,
		$0=g(L_tu,v)+g(u,L_tv)=-2g(u,v)$ for $u,v\in U$.
		Thus $U$ is totally isotropic, and
		$2nm\leq n(n+m)$, equivalently $m\leq n$.
		The metric of Proposition~\ref{prop:flat-dual-family} for $m=n$ has
		$L_U=0$ (the same construction also works for $n=1$).
	\end{proof}
	
	\begin{remark}
		For $n=1$, without the restriction on $L_U$, the algebra
		$\mathfrak g_{1,m}$ admits a flat Lorentzian metric for every $m\geq1$.
		Indeed, write $U=\R e\oplus W$, with $\dim W=m-1$.
		The brackets are $[t,e]=-e$, $[t,x]=-x$ for $x\in W$, and $[U,U]=0$.
		Take $g(t,e)=1$, $g(t,t)=g(e,e)=0$, $W\perp\operatorname{span}(t,e)$,
		and any positive-definite form $q$ on $W$. The Koszul formula yields
		\[
		L_t t=t,\quad L_t e=-e,\quad L_t x=0,\quad L_e=0,
		\qquad L_x t=x,\quad L_x y=-q(x,y)e,\quad L_x e=0
		\]
		for $x,y\in W$. Directly, $[L_t,L_x]=-L_x$ and $[L_x,L_y]=0$;
		all remaining representation identities follow from $L_e=0$.
		The metric is therefore flat, of signature $(m,1)$.
		
		For $n\geq2$, the unrestricted flatness problem for $m\notin\{1,n\}$
		remains open in this work. The preceding restriction concerns only
		flat realizations in which the translation ideal has zero linear part;
		it is not an obstruction for arbitrary flat metrics when $m>n$.
	\end{remark}
	
	\section{Neutral VSI metrics and the null cone}
	\label{sec:neutral-vsi}
	
	We use the orthogonal null cone and the natural grading of $\an$
	to construct neutral VSI metrics, then determine the rigidity of
	the conformal-derivation criterion.
	
	\subsection{Geometric preliminaries}
	
	\begin{Def}
		A pseudo-Riemannian Lie algebra is a pair
		$(\mathfrak{g},g)$, where $\mathfrak{g}$ is a
		finite-dimensional real Lie algebra and $g$
		is a non-degenerate symmetric bilinear form
		on $\mathfrak{g}$.
	\end{Def}
	
	If $G$ is a Lie group with Lie algebra
	$\mathfrak{g}$, then $g$ determines a unique
	left-invariant pseudo-Riemannian metric on $G$.
	
	\begin{Def}
		A pseudo-Riemannian metric is said to be
		neutral if its signature is of the form $(m,m)$.
	\end{Def}
	
	A Witt basis of a neutral vector space
	$(E,g)$ is a basis
	\[
	(e_1,\ldots,e_m,f_1,\ldots,f_m)
	\]
	such that
	\[
	g(e_i,e_j)=g(f_i,f_j)=0,
	\qquad
	g(e_i,f_j)=\delta_{ij}.
	\]
	In such a basis, the Gram matrix of $g$ is
	\[
	G=
	\begin{pmatrix}
		0&I_m\\
		I_m&0
	\end{pmatrix}.
	\]
	
	The Levi-Civita product of a pseudo-Riemannian
	Lie algebra $(\mathfrak{g},g)$ is determined
	by the Koszul formula
	\begin{equation}\label{eq:koszul}
		\begin{split}
			2g(\nabla_xy,z)
			={}&g([x,y],z)-g([y,z],x)\\
			&+g([z,x],y).
		\end{split}
	\end{equation}
	
	Writing $L_xy=\nabla_xy$, the curvature
	operator is given by
	\begin{equation}\label{eq:curvature}
		R(x,y)=[L_x,L_y]-L_{[x,y]}.
	\end{equation}
	
	The Ricci tensor is defined by
	\[
	\operatorname{ric}(x,y)
	=\operatorname{tr}(z\mapsto R(z,x)y).
	\]
	
	The Ricci operator $\operatorname{Ric}$ is
	characterized by
	\[
	g(\operatorname{Ric}(x),y)
	=\operatorname{ric}(x,y),
	\]
	and the scalar curvature is
	\[
	\operatorname{Scal}
	=\operatorname{tr}(\operatorname{Ric}).
	\]
	
	\subsection{Scalar curvature invariants and VSI metrics}
	
	\begin{Def}
		A scalar polynomial curvature invariant is a
		complete contraction, with respect to the metric,
		of a tensor product of the form
		\[
		R^{\otimes k_0}
		\otimes(\nabla R)^{\otimes k_1}
		\otimes\cdots\otimes
		(\nabla^rR)^{\otimes k_r},
		\]
		where the integers $k_i$ are nonnegative and
		are not all zero.
	\end{Def}
	
	Typical examples of scalar polynomial curvature
	invariants are
	\[
	\operatorname{Scal},\qquad
	R_{ijkl}R^{ijkl},\qquad
	\operatorname{ric}_{ij}\operatorname{ric}^{ij},
	\]
	as well as
	\[
	\nabla_mR_{ijkl}\nabla^mR^{ijkl}.
	\]
	
	\begin{Def}
		A pseudo-Riemannian metric is said to be
		$\mathrm{VSI}_k$ if all scalar polynomial
		curvature invariants involving the curvature
		tensor and its covariant derivatives up to
		order $k$ vanish identically.
		
		It is said to be VSI (vanishing scalar invariants) if it is $\mathrm{VSI}_k$ for
		every nonnegative integer $k$.
	\end{Def}
	
	Clearly,
	\[
	R=0
	\Longrightarrow \mathrm{VSI}
	\Longrightarrow\cdots
	\Longrightarrow\mathrm{VSI}_1
	\Longrightarrow\mathrm{VSI}_0.
	\]
	
	In indefinite signature, the converse
	implications do not hold in general.
	
	\begin{pro}\label{prop:nilpotent-ricci}
		The Ricci operator of a $\mathrm{VSI}_0$
		pseudo-Riemannian manifold is nilpotent
		at every point.
	\end{pro}
	
	\begin{proof}
		For every positive integer $k$, the quantity
		\[
		\operatorname{tr}(\operatorname{Ric}^k)
		\]
		is a scalar polynomial curvature invariant.
		Hence
		\[
		\operatorname{tr}(\operatorname{Ric}^k)=0.
		\]
		By Newton's identities, the characteristic
		polynomial of $\operatorname{Ric}$ is
		\[
		P_{\operatorname{Ric}}(X)=X^N,
		\]
		where $N$ is the dimension of the manifold.
		The conclusion follows from the
		Cayley--Hamilton theorem.
	\end{proof}
	
	\subsection{The space of Lie brackets}
	
	Let $E$ be a real vector space of dimension $N$.
	Consider the vector space
	\[
	\mathcal{W}_{\mathrm{br}}=\Lambda^2E^*\otimes E.
	\]
	Its elements are skew-symmetric bilinear maps
	from $E\times E$ to $E$.
	
	The set of Lie brackets on $E$ is the
	algebraic set
	\[
	\mathcal{L}(E)
	=
	\left\{
	\mu\in\mathcal{W}_{\mathrm{br}}:
	\sum_{\mathrm{cyclic}}
	\mu(\mu(x,y),z)=0
	\right\}.
	\]
	
	The general linear group $GL(E)$ acts on
	$\mathcal{W}_{\mathrm{br}}$ by
	\begin{equation}\label{eq:bracket-action}
		(A\cdot\mu)(x,y)
		=A\mu(A^{-1}x,A^{-1}y).
	\end{equation}
	
	Two Lie brackets determine isomorphic
	Lie algebras if and only if they belong
	to the same $GL(E)$-orbit.
	
	The corresponding infinitesimal
	representation is given by
\begin{equation}\label{eq:infinitesimal-action}
(\pi(D)\mu)(x,y)=D\mu(x,y)-\mu(Dx,y)-\mu(x,Dy).
\end{equation}
In particular,
	\begin{equation}\label{eq:derivation-action}
		\pi(D)\mu=0
		\quad\Longleftrightarrow\quad
		D\in\operatorname{Der}(E,\mu).
	\end{equation}
	
	Moreover,
	\begin{equation}\label{eq:identity-action}
		\pi(I_E)\mu=-\mu.
	\end{equation}
	
	\subsection{The null cone}
	
	Fix a non-degenerate symmetric bilinear form
	$g$ of signature $(p,q)$ on $E$.
	
	The orthogonal group
	\[
	O(E,g)
	=
	\{A\in GL(E):g(Ax,Ay)=g(x,y)\}
	\]
	acts on $\mathcal{W}_{\mathrm{br}}$ by restriction of
	\eqref{eq:bracket-action}.
	
	\begin{Def}
		The null cone associated with the orthogonal
		action on $\mathcal{W}_{\mathrm{br}}$ is defined by
		\[
		\mathcal{N}_g
		=
		\left\{
		\mu\in\mathcal{W}_{\mathrm{br}}:
		0\in\overline{O(E,g)\cdot\mu}
		\right\},
		\]
		where the closure is taken in the usual
		topology of $\mathcal{W}_{\mathrm{br}}$.
	\end{Def}
	
	The following result provides a fundamental
	link between the null cone and the
	geometry of left-invariant VSI metrics.
	
	\begin{theorem}[Hervik {\cite{Hervik2024}}]
		\label{thm:null-cone}
		Let $(E,\mu,g)$ be a pseudo-Riemannian
		Lie algebra. If
		\[
		\mu\in\mathcal{N}_g,
		\]
		then the associated left-invariant
		pseudo-Riemannian metric is VSI.
	\end{theorem}
	
	\begin{proof}
		Every scalar polynomial curvature invariant
		of a left-invariant metric can be expressed
		as an $O(E,g)$-invariant polynomial
		\[
		P:\mathcal{W}_{\mathrm{br}}\longrightarrow\mathbb{R}.
		\]
		
		Since $\mu$ belongs to the null cone,
		there exists a sequence $(A_k)$ in $O(E,g)$
		such that
		\[
		A_k\cdot\mu\longrightarrow0.
		\]
		
		By invariance and continuity,
		\[
		P(\mu)=P(A_k\cdot\mu)
		\longrightarrow P(0).
		\]
		
		The zero bracket corresponds to an Abelian
		Lie algebra, whose left-invariant
		pseudo-Riemannian metrics are flat.
		Consequently, $P(0)=0$.
		
		It follows that all scalar polynomial
		curvature invariants vanish.
	\end{proof}
	
	\begin{remark}
		In this paper, membership of the Lie bracket
		in the null cone is used as a sufficient
		condition for the VSI property.
		No converse is assumed.
	\end{remark}
	
	\subsection{An algebraic criterion for VSI metrics}
	
	In the framework of Hervik \cite{Hervik2024,Hervik2024II}, a conformal
	derivation provides the following sufficient condition for VSI.
	
	\begin{pro}\label{prop:conformal-derivation}
		Let $(\mathfrak{g},g)$ be a pseudo-Riemannian
		Lie algebra with Lie bracket $\mu$.
		
		Suppose that there exist a derivation
		$D\in\operatorname{Der}(\mathfrak{g})$
		and a nonzero real number $\lambda$ such that
		\begin{equation}\label{eq:conformal-derivation}
			D+D^{*g}=\lambda I_{\mathfrak{g}},
		\end{equation}
		where $D^{*g}$ denotes the adjoint of $D$
		with respect to $g$.
		
		Then $\mu\in\mathcal{N}_g$.
		In particular, the associated left-invariant
		pseudo-Riemannian metric is VSI.
	\end{pro}
	
	\begin{proof}
		Set
		\[
		K=D-\frac{\lambda}{2}I_{\mathfrak{g}}.
		\]
		Equation \eqref{eq:conformal-derivation}
		implies that
		\[
		K+K^{*g}=0.
		\]
		Thus
		\[
		\exp(tK)\in O(\mathfrak{g},g)
		\]
		for every $t\in\mathbb{R}$.
		
		Since $D$ is a derivation, we have
		$\pi(D)\mu=0$. Therefore, using
		\eqref{eq:identity-action}, we obtain
		\[
		\pi(K)\mu
		=\pi(D)\mu-\frac{\lambda}{2}\pi(I)\mu
		=\frac{\lambda}{2}\mu.
		\]
		
		Consequently,
		\[
		\exp(tK)\cdot\mu=e^{\lambda t/2}\mu.
		\]
		
		If $\lambda>0$, let $t\to-\infty$.
		If $\lambda<0$, let $t\to+\infty$.
		In both cases, the bracket converges to zero.
		
		Hence $\mu\in\mathcal{N}_g$, and the result
		follows from Theorem \ref{thm:null-cone}.
	\end{proof}
	
	\subsection{Neutral VSI metrics on graded Lie algebras}
	
	The grading construction is a direct application of this criterion.
	
	\begin{theorem}\label{thm:graded-vsi}
		Let
		\[
		\mathfrak{g}
		=\bigoplus_{k\in\mathbb{Z}}\mathfrak{g}_k
		\]
		be a finite-dimensional $\mathbb{Z}$-graded
		real Lie algebra.
		
		Assume that there exists an odd integer $r$
		such that
		\begin{equation}\label{eq:graded-symmetry}
			\dim\mathfrak{g}_k
			=\dim\mathfrak{g}_{r-k}
		\end{equation}
		for every $k\in\mathbb{Z}$.
		
		Then $\mathfrak{g}$ admits a neutral VSI metric.
		
		More precisely, every non-degenerate symmetric
		bilinear form $g$ satisfying
		\begin{equation}\label{eq:graded-metric}
			g(\mathfrak{g}_k,\mathfrak{g}_l)=0
			\qquad\text{whenever }k+l\neq r
		\end{equation}
		defines a neutral VSI metric.
	\end{theorem}
	
	\begin{proof}
		Since $r$ is odd, the involution
		\[
		k\longmapsto r-k
		\]
		has no fixed points in $\mathbb{Z}$.
		
		By \eqref{eq:graded-symmetry}, each homogeneous
		component $\mathfrak{g}_k$ can be paired
		non-degenerately with $\mathfrak{g}_{r-k}$.
		
		Thus a symmetric bilinear form satisfying
		\eqref{eq:graded-metric} can be constructed,
		and its signature is neutral.
		
		Consider the grading derivation
		\[
		D|_{\mathfrak{g}_k}=kI_{\mathfrak{g}_k}.
		\]
		
		For $x\in\mathfrak{g}_k$ and
		$y\in\mathfrak{g}_l$, we have
		\[
		g(Dx,y)+g(x,Dy)=(k+l)g(x,y).
		\]
		
		By \eqref{eq:graded-metric}, this gives
		\[
		g(Dx,y)+g(x,Dy)=rg(x,y).
		\]
		
		Hence
		\[
		D+D^{*g}=rI_{\mathfrak{g}}.
		\]
		Since $r\neq0$, Proposition
		\ref{prop:conformal-derivation} applies
		and proves that $g$ is VSI.
	\end{proof}
	
	\subsection{Application to affine Lie algebras}
	
	Recall from Proposition \ref{prop:grading}
	that the affine Lie algebra
	\[
	\mathfrak{a}_n
	=\mathfrak{aff}(\mathbb{R}^n)
	\]
	admits the natural grading
	\[
	\mathfrak{a}_n
	=\bigoplus_{k=1-n}^{n}\mathfrak{a}_n^k,
	\]
	where
	\[
	\mathfrak{a}_n^k
	=\operatorname{span}
	\{E_{ij}:j-i=k\}.
	\]
	
	Moreover,
	\[
	\dim\mathfrak{a}_n^k
	=\dim\mathfrak{a}_n^{1-k}
	=n+1-k,
	\qquad 1\leq k\leq n.
	\]
	
	We are now in a position to establish the
	following existence theorem.
	
	\begin{theorem}\label{thm:affine-neutral-vsi}
		For every positive integer $n$, the affine
		Lie group $\operatorname{Aff}(\mathbb{R}^n)$
		admits a left-invariant VSI metric of
		neutral signature
		\[
		\left(
		\frac{n(n+1)}2,
		\frac{n(n+1)}2
		\right).
		\]
		
		More precisely, every non-degenerate
		symmetric bilinear form $g$ on
		$\mathfrak{a}_n$ satisfying
		\begin{equation}\label{eq:affine-vsi-metric}
			g(\mathfrak{a}_n^k,\mathfrak{a}_n^l)=0
			\qquad\text{whenever }k+l\neq1
		\end{equation}
		defines a VSI metric.
	\end{theorem}
	
	\begin{proof}
		The result follows directly from
		Theorem \ref{thm:graded-vsi} with $r=1$.
		
		For completeness, we provide an explicit
		orthogonal contraction of the Lie bracket.
		
		Using the matrix realization of
		$\mathfrak{a}_n$, consider
		\[
		H_{\mathrm{gr}}=\operatorname{diag}(n,n-1,\ldots,1,0).
		\]
		
		The grading derivation is the inner
		derivation $D=\operatorname{ad}_{H_{\mathrm{gr}}}$, since
		\[
		[H_{\mathrm{gr}},E_{ij}]=(j-i)E_{ij}.
		\]
		
		Set
		\[
		K=2D-I_{\mathfrak{a}_n}.
		\]
		Then
		\[
		K|_{\mathfrak{a}_n^k}
		=(2k-1)I_{\mathfrak{a}_n^k}.
		\]
		
		Condition \eqref{eq:affine-vsi-metric}
		implies that $K$ is skew-symmetric with
		respect to $g$, because
		\[
		(2k-1)+(2(1-k)-1)=0.
		\]
		
		Therefore,
		\[
		A_t=\exp(tK)\in O(\mathfrak{a}_n,g).
		\]
		
		On the other hand,
		\[
		\pi(K)\mu
		=2\pi(D)\mu-\pi(I)\mu
		=\mu.
		\]
		It follows that
		\[
		A_t\cdot\mu=e^t\mu.
		\]
		
		Letting $t\to-\infty$, we obtain
		\[
		\lim_{t\to-\infty}A_t\cdot\mu=0.
		\]
		
		Hence the affine Lie bracket belongs to
		the null cone associated with $g$.
		The VSI property follows from
		Theorem \ref{thm:null-cone}.
		For $n=1$, the forms satisfying \eqref{eq:affine-vsi-metric}
		are nonzero scalar multiples of the flat Lorentzian form
		at the end of Section~\ref{sec:flat}; hence they are flat.
	\end{proof}
	
	\begin{corollary}\label{cor:nonflat-vsi}
		For every $n\geq2$, every metric satisfying
		\eqref{eq:affine-vsi-metric} is a non-flat left-invariant
		neutral VSI metric on $\Aff(\R^n)$. In particular, its curvature
		tensor is nonzero, although all scalar polynomial curvature
		invariants of every order vanish identically.
	\end{corollary}
	\begin{proof}
		The VSI property and the neutral signature follow from
		Theorem~\ref{thm:affine-neutral-vsi}. Flatness is excluded by
		Theorem~\ref{thm:nonexistence-flat-affine} for $n\geq2$.
	\end{proof}
	
	\begin{remark}[The previously known six-dimensional case]\label{rem:hervik-affine2}
		The case $n=2$ of Theorem~\ref{thm:affine-neutral-vsi} is already
		known at the level of existence. In the notation of
		\cite[Section~5.3, Eq.~(17)]{Hervik2024}, the six-dimensional algebra
		$\mathfrak{sl}(2,\R)\ltimes\mathfrak{s}_{3,1,a=1}$ has radical
		$\R t\ltimes_{I_2}\R^2$, with the standard action of the Levi factor
		on $\R^2$ and trivial action on $t$. Explicitly, if $e_1,\ldots,e_6$
		are the basis vectors of that equation, with parameter $\alpha\neq0$,
		the assignment
		\[
		(e_1,e_2,e_3,e_4,e_5,e_6)\longmapsto
		(E_{12},E_{23},E_{11}-E_{22},E_{13},-\alpha(E_{11}+E_{22}),E_{21})
		\]
		defines an isomorphism $\Phi$ onto $\mathfrak a_2$. Indeed, write
		$F_i=\Phi(e_i)$. The matrix commutator gives precisely the nine nonzero
		brackets in \cite[Eq.~(17)]{Hervik2024} (up to antisymmetry):
		\[
		\begin{alignedat}{2}
			[F_3,F_6]&=-2F_6, &\qquad [F_1,F_3]&=-2F_1,\\
			[F_3,F_4]&=F_4, &[F_2,F_3]&=F_2,\\
			[F_1,F_2]&=F_4, &[F_1,F_6]&=F_3,\\
			[F_4,F_6]&=-F_2, &[F_2,F_5]&=\alpha F_2,\\
			[F_4,F_5]&=\alpha F_4. &&
		\end{alignedat}
		\]
		All other brackets of distinct basis vectors vanish, up to antisymmetry.
		Since $\alpha\neq0$, the six images form a basis of $\mathfrak a_2$.
		This identifies the underlying Lie algebra, without requiring the two
		metric constructions to coincide.
		It is also recorded in \cite[Section~6.3, Table~4]{Hervik2024II},
		as part of the classification up to dimension six. The contribution
		here is the uniform construction for all $n$, the non-flatness
		obstruction in arbitrary dimension, the rigidity of the conformal
		criterion, and the Lorentzian obstruction, not the first existence
		proof in dimension six.
	\end{remark}
	
	\begin{pro}[Maximal dimension of a nilpotent subalgebra]\label{prop:max-nilpotent-affine}
		Every nilpotent Lie subalgebra of $\mathfrak a_n$ has dimension at most
		$n(n+1)/2$, and this bound is attained by
		$\mathfrak n_+=\bigoplus_{k\geq1}\mathfrak a_n^k$.
	\end{pro}
	\begin{proof}
		Let $\mathfrak u$ be a nilpotent subalgebra of $\mathfrak a_n$.
		Its complexification acts faithfully on $E=\C^{n+1}$ by the affine
		matrix representation. By the generalized weight-space decomposition
		for representations of nilpotent complex Lie algebras
		(\cite[Chapter II, Proposition~2.4, p.~130]{Knapp2002}),
		$E=\bigoplus_{i=0}^r E_{\lambda_i}$, where each summand is invariant
		and $\lambda_i$ is a distinct weight. Lie's theorem gives an upper
		triangular realization on each summand, with scalar diagonal
		$\lambda_i(x)$ for $x\in\mathfrak u_\C$.
		The last-coordinate functional has invariant kernel and trivial
		one-dimensional quotient, since the last row of every affine matrix
		is zero. Thus the zero weight occurs; write $\lambda_0=0$.
		Put $d_i=\dim E_{\lambda_i}$, so $d_i\geq1$ and
		$\sum_{i=0}^r d_i=n+1$.
		On the $i$-th weight space write the matrix of $x\in\mathfrak u_\C$
		as $\lambda_i(x)I_{d_i}+N_i(x)$, where $N_i(x)$ is strictly upper
		triangular. The linear map
		\[
		x\longmapsto\bigl(N_0(x),\lambda_1(x),N_1(x),\ldots,
		\lambda_r(x),N_r(x)\bigr)
		\]
		is injective: if its value is zero, then all blocks of the matrix
		of $x$ vanish (including the zero-weight block, since $\lambda_0=0$),
		and faithfulness gives $x=0$. A strictly upper triangular
		$d_i\times d_i$ matrix has $d_i(d_i-1)/2$ independent entries,
		and there are at most $r$ scalar diagonal parameters. Hence
		\begin{align*}
			\dim_{\R}\mathfrak u=\dim_{\C}\mathfrak u_\C
			&\leq\sum_{i=0}^r\frac{d_i(d_i-1)}2+r\\
			&=\frac{n(n+1)}2-\sum_{0\leq i<j\leq r}d_i d_j+r\\
			&\leq\frac{n(n+1)}2,
		\end{align*}
		where the last inequality follows from
		$\sum_{i<j}d_i d_j\geq d_0\sum_{i=1}^r d_i\geq r$.
		Equality is attained by the strictly upper triangular
		$(n+1)\times(n+1)$ matrices, which form the nilpotent subalgebra
		$\mathfrak n_+=\bigoplus_{k\geq1}\mathfrak a_n^k$.
	\end{proof}
	
	\begin{corollary}[Signature restriction for the bracket null cone]\label{cor:only-neutral-null-cone}
		Let $p+q=n(n+1)$. There exists a non-degenerate symmetric bilinear
		form of signature $(p,q)$ on $\mathfrak a_n$ for which the affine
		bracket lies in the orthogonal null cone if and only if $p=q$.
	\end{corollary}
	\begin{proof}
		Since the affine bracket is nonzero, definite signatures are excluded
		by compactness of the orthogonal group. Assume $1\leq p\leq q$ and
		write $N=p+q$. For $n\geq2$, Hervik's result
		\cite[Corollary~7.2, p.~21]{Hervik2024} implies the existence of a
		nilpotent subalgebra of dimension $q$. We include a direct argument
		for the dimension bound needed here, based on the real
		Hilbert--Mumford criterion \cite{Birkes1971}.
		
		If $\mu\in\mathcal N_g$, real reductivity of $O(p,q)$ and that
		criterion give a hyperbolic element $K\in\mathfrak{so}(\an,g)$
		(i.e., diagonalizable over $\R$ with real eigenvalues) such that
		$\exp(tK)\cdot\mu\to0$ as $t\to+\infty$. Write
		$\an=\bigoplus_s E_s$ for its real eigenspace decomposition.
		For $x\in E_a$ and $y\in E_b$, the $E_c$ component of
		$(\exp(tK)\cdot\mu)(x,y)$ is
		$e^{t(c-a-b)}[x,y]_c$. Thus
		\[
		[E_a,E_b]\subseteq\bigoplus_{c<a+b}E_c.
		\]
		In particular, $\mathfrak u=\bigoplus_{s\leq0}E_s$ is a subalgebra.
		If its bracket is nonzero, let $\delta>0$ be the minimum of the
		finitely many positive differences $a+b-c$ for which
		$[E_a,E_b]_c\neq0$ and $a,b\leq0$.
		Every nonzero component of an iterated bracket of $j$ elements of
		$\mathfrak u$ then has weight at most $-(j-1)\delta$, by induction.
		Since the spectrum is finite, all such brackets vanish for large $j$.
		Thus $\mathfrak u$ is nilpotent (also trivially if its bracket is zero).
		
		Skew-adjointness of $K$ gives $(a+b)g(x,y)=0$ for $x\in E_a$,
		$y\in E_b$.
		Consequently $E_+=\bigoplus_{s>0}E_s$ is totally isotropic,
		so $\dim E_+\leq p$ and
		\[
		\dim\mathfrak u=N-\dim E_+\geq q.
		\]
		This is consistent with Hervik's exact dimension-$q$ statement:
		a nilpotent Lie algebra has subalgebras of every dimension up to
		its own, by successive quotients by one-dimensional central ideals.
		Proposition~\ref{prop:max-nilpotent-affine} now implies
		$q\leq N/2$, hence $p=q$. The converse is the explicit contraction
		in Theorem~\ref{thm:affine-neutral-vsi}.
		For $n=1$, the only indefinite signature is already neutral, and
		the same construction applies.
	\end{proof}
	
	\begin{remark}
		In particular, the obstruction to Lorentzian null-cone membership
		for $n\geq2$ is independent of the conformal-derivation criterion.
		This does not, by itself, exclude arbitrary Lorentzian VSI metrics:
		one must not identify curvature VSI with bracket null-cone membership
		without a converse theorem. Section~\ref{sec:kundt} provides the
		independent geometric argument, while other non-neutral VSI signatures
		are not ruled out by this corollary alone.
	\end{remark}
	
	\begin{example}[An explicit non-flat VSI metric on $\mathfrak a_2$]
		\label{ex:nonflat-vsi-a2}
		In the matrix realization of $\mathfrak a_2$, let
		\[
		(a,b,c,d,p,q)=(E_{11},E_{22},E_{12},E_{23},E_{21},E_{13}).
		\]
		The degrees of these six vectors are respectively
		$0,0,1,1,-1,2$. Define a symmetric bilinear form $g$ by
		\[
		g(a,c)=g(b,d)=g(p,q)=1,
		\]
		with all other pairings of basis vectors zero, apart from those
		obtained by symmetry. This form is non-degenerate, of signature
		$(3,3)$, and satisfies \eqref{eq:affine-vsi-metric}. It is therefore
		VSI by Theorem~\ref{thm:affine-neutral-vsi}.
		
		We now verify non-flatness directly, without invoking the general
		obstruction. Since $[a,b]=0$, the Koszul formula
		\eqref{eq:koszul}, together with the matrix commutator, gives
		\[
		\nabla_a a=-a,\qquad
		\nabla_b b=-b,\qquad
		\nabla_a b=\nabla_b a=\tfrac12 a.
		\]
		Indeed, for $z$ in the ordered basis $(a,b,c,d,p,q)$,
		the values of $2g(\nabla_a b,z)$ and $2g(\nabla_b b,z)$ are,
		respectively, $(0,0,1,0,0,0)$ and $(0,0,0,-2,0,0)$.
		With the curvature convention \eqref{eq:curvature}, we obtain
		\begin{align*}
			R(a,b)b
			&=\nabla_a\nabla_b b-\nabla_b\nabla_a b
			-\nabla_{[a,b]}b\\
			&=-\tfrac12 a-\tfrac14 a=-\tfrac34 a.
		\end{align*}
		In particular, $g(R(a,b)b,c)=-3/4\neq0$. Thus this neutral
		VSI metric has a nonzero curvature tensor, as asserted in
		Corollary~\ref{cor:nonflat-vsi}.
		
		We also compute its Ricci tensor. For reproducibility, the entire
		Levi-Civita product obtained from \eqref{eq:koszul} is given below;
		rows represent the first argument and columns the second.
		\begingroup
		\renewcommand{\arraystretch}{1.4}
		\setlength{\arraycolsep}{7pt}
		\[
		\begin{array}{c|rrrrrr}
			\nabla & a&b&c&d&p&q\\ \hline
			a&-a&\tfrac12a&c-\tfrac12d&0&-p&q\\
			b&\tfrac12a&-b&-\tfrac12c&d&0&0\\
			c&-\tfrac12d&\tfrac12c&-q&q&a-b&0\\
			d&0&0&0&0&0&0\\
			p&0&-p&0&0&0&d\\
			q&0&0&0&0&0&0
		\end{array}
		\]
		\endgroup
		Using $R(x,y)=[L_x,L_y]-L_{[x,y]}$ and
		$\operatorname{ric}(x,y)=\operatorname{tr}(z\mapsto R(z,x)y)$,
		one obtains, in the same ordered basis,
		\[
		[\operatorname{ric}]=-\tfrac32
		\begin{pmatrix}
			0&0&0&0&0&0\\0&1&0&0&0&0\\0&0&0&0&1&0\\
			0&0&0&0&0&0\\0&0&1&0&0&0\\0&0&0&0&0&0
		\end{pmatrix}.
		\]
		In particular, the only nonzero entries, up to symmetry, are
		$\operatorname{ric}(b,b)=\operatorname{ric}(c,p)=-3/2$.
		Raising one index with $g$ gives
		\[
		\Ric(b)=-\tfrac32 d,\qquad \Ric(c)=-\tfrac32 q,\qquad
		\Ric(p)=-\tfrac32 a,\qquad \Ric(a)=\Ric(d)=\Ric(q)=0.
		\]
		Hence $\Ric\neq0$, $\Ric^2=0$, and $\operatorname{rank}\Ric=3$,
		with three Jordan blocks of size two. This illustrates
		Proposition~\ref{prop:nilpotent-ricci}: the Ricci tensor does not
		vanish even though every scalar curvature invariant vanishes.
	\end{example}
	
	\subsection{Rigidity of the conformal-derivation criterion}
	
	We now show that the preceding family exhausts the metrics arising
	from Proposition~\ref{prop:conformal-derivation}, up to automorphisms.
	This is a statement about conformal derivations, not a classification
	of all VSI metrics.
	Since all derivations are inner, the criterion on $\an$ is equivalent
	to the existence of a non-Killing left-invariant conformal vector field:
	for the left-invariant field $x$ corresponding to $x\in\an$,
	$(\mathcal L_xg)(y,z)=-g([x,y],z)-g(y,[x,z])$ on invariant fields.
	For general results on such fields, see \cite{ZhangChen2020}. The theorem
	below identifies the possible spectra and metrics specifically for $\an$.

	\begin{theorem}\label{thm:conformal-classification}
		Let $n\geq1$ and let $g$ be a non-degenerate symmetric bilinear form on
		$\an$. The following assertions are equivalent:
		\begin{enumerate}
			\item There exist $D\in\Der(\an)$ and $\lambda\in\R\setminus\{0\}$
			with $D+D^{*g}=\lambda I$.
			\item There exists $\Phi\in\operatorname{Aut}(\an)$ such that the
			pullback $\Phi^*g$ satisfies \eqref{eq:affine-vsi-metric}.
		\end{enumerate}
		Moreover, if $D=\ad_{(A,u)}$ satisfies the first condition, then
		\begin{equation}\label{eq:conformal-spectrum}
			\operatorname{Spec}(A)=\{\lambda,2\lambda,\ldots,n\lambda\},
		\end{equation}
		with each eigenvalue of multiplicity one, and $D$ is conjugate under
		an automorphism to $\lambda\ad_{H_{\mathrm{gr}}}$, where
		$H_{\mathrm{gr}}=(\operatorname{diag}(n,n-1,\ldots,1),0)$.
		In particular, $g$ is VSI and has neutral signature
		$\bigl(n(n+1)/2,n(n+1)/2\bigr)$.
	\end{theorem}
	\begin{proof}
		By Proposition~\ref{prop:complete-affine}, $D=\ad_{(A,u)}$ for some
		$(A,u)\in\an$. Let $\alpha_1,\ldots,\alpha_n$ be the complex eigenvalues
		of $A$, counted with algebraic multiplicity. Relative to
		$\mathfrak{gl}(n,\R)\oplus V$, the matrix of $D$ is block lower triangular,
		with diagonal blocks $\ad_A$ and $A$. Consequently the spectrum,
		with multiplicities, consists of $\alpha_i-\alpha_j$ and $\alpha_i$.
		For a complex variable $z$, put
		\[
		F(z)=\sum_{i=1}^n e^{\alpha_i z},\qquad X(z)=e^{\lambda z}.
		\]
		The trace of the exponential of $D$ is $F(z)F(-z)+F(z)$.
		Since $D^{*g}$ has the same characteristic polynomial as $D$ and
		$D^{*g}=\lambda I-D$, the trace of $\exp(zD)$ equals that of
		$\exp(z(\lambda I-D))$. Hence
		\begin{equation}\label{eq:exp-symmetry}
			F(z)-X(z)F(-z)=(X(z)-1)F(z)F(-z).
		\end{equation}
		Rearranging yields
		\begin{equation}\label{eq:exp-factorization}
			\bigl((X-1)F(z)+X\bigr)
			\bigl((X-1)F(-z)-1\bigr)=-X.
		\end{equation}
		
		Let $\Gamma\subset(\C,+)$ be the subgroup generated by $\lambda$
		and the $\alpha_i$. It is finitely generated and torsion-free, hence
		isomorphic to $\mathbb Z^r$ for some $r$. The exponential functions
		$e^{\gamma z}$, for distinct $\gamma\in\Gamma$, are linearly independent
		(as follows by differentiating at zero and using a Vandermonde matrix).
		Thus their finite linear combinations form an algebra isomorphic to
		the Laurent polynomial ring $\C[x_1^{\pm1},\ldots,x_r^{\pm1}]$.
		Its units are precisely the nonzero scalar multiples of monomials:
		this follows, for example, by comparing maximal and minimal powers in
		each variable in a product equal to one.
		Equation \eqref{eq:exp-factorization} shows that its first factor is
		a unit. Evaluating at $z=0$ fixes the scalar factor to be one. Therefore
		\[
		(X-1)F(z)+X=e^{az},\qquad a\in\Gamma.
		\]
		Differentiating at zero and using $F(0)=n$ gives $a=(n+1)\lambda$.
		It follows, by the finite geometric series identity, that
		\[
		F(z)=\sum_{k=1}^n e^{k\lambda z}.
		\]
		Linear independence of distinct exponential functions proves
		\eqref{eq:conformal-spectrum}. In particular, $A$ is diagonalizable
		over $\R$ and invertible.
		
		By Proposition~\ref{prop:automorphisms-affine}, choose $P$ such that
		$PAP^{-1}=\lambda\operatorname{diag}(n,\ldots,1)$ and then choose
		$w=(PAP^{-1})^{-1}Pu$. The automorphism $\Psi=\Phi_{P,w}$ sends
		$(A,u)$ to $\lambda H_{\mathrm{gr}}$. Thus the transported metric
		$g'=(\Psi^{-1})^*g$ satisfies
		\[
		g'([H_{\mathrm{gr}},x],y)+g'(x,[H_{\mathrm{gr}},y])=g'(x,y).
		\]
		For $x\in\mathfrak a_n^k$ and $y\in\mathfrak a_n^l$ this becomes
		$(k+l-1)g'(x,y)=0$. This proves the second assertion with
		$\Phi=\Psi^{-1}$. Conversely, any metric satisfying
		\eqref{eq:affine-vsi-metric} makes $\ad_{H_{\mathrm{gr}}}$ a conformal derivation with
		$\lambda=1$; transporting by an automorphism preserves the condition.
		Finally, each complementary pair of degrees $k$ and $1-k$ is
		isotropic and paired non-degenerately, and there is no degree $1/2$.
		The signature is therefore neutral and the VSI property follows from
		Proposition~\ref{prop:conformal-derivation}.
	\end{proof}
	
	\begin{corollary}\label{cor:conformal-signature}
		No metric of non-neutral signature on $\an$ admits a derivation with
		nonzero scalar symmetric part. For $n\geq2$, all metrics admitted by
		this criterion are non-flat VSI metrics.
	\end{corollary}
	\begin{proof}
		Combine Theorem~\ref{thm:conformal-classification} with
		Theorem~\ref{thm:nonexistence-flat-affine}.
		Alternatively, the signature restriction follows from
		Corollary~\ref{cor:only-neutral-null-cone}, since
		Proposition~\ref{prop:conformal-derivation} places the bracket in the
		orthogonal null cone. The spectral argument in
		Theorem~\ref{thm:conformal-classification} also provides the stronger
		classification up to automorphisms.
	\end{proof}

	\subsection{Parameter space of the constructed metrics}
	
	For every $k=1,\ldots,n$, choose a
	non-degenerate bilinear pairing
	\[
	B_k:
	\mathfrak{a}_n^k
	\times\mathfrak{a}_n^{1-k}
	\longrightarrow\mathbb{R}.
	\]
	
	Set $d_k=n+1-k$.
	
	With respect to suitable bases adapted to
	the homogeneous decomposition, the Gram
	matrix of the resulting metric is
	\[
	G=
	\bigoplus_{k=1}^{n}
	\begin{pmatrix}
		0&B_k\\
		B_k^T&0
	\end{pmatrix},
	\qquad
	B_k\in GL(d_k,\mathbb{R}).
	\]
	
	\begin{corollary}\label{cor:family-vsi}
		The affine Lie algebra $\mathfrak{a}_n$
		admits a family $\mathcal{F}_n$ of neutral
		VSI metrics parametrized by
		\[
		\mathcal{F}_n
		\simeq\prod_{k=1}^{n}GL(k,\mathbb{R}).
		\]
		In particular,
		\[
		\dim\mathcal{F}_n
		=\frac{n(n+1)(2n+1)}6.
		\]
	\end{corollary}
	
	\begin{proof}
		Every non-degenerate pairing $B_k$ determines
		a neutral bilinear form on
		\[
		\mathfrak{a}_n^k
		\oplus\mathfrak{a}_n^{1-k}.
		\]
		The direct sum of these bilinear forms
		satisfies \eqref{eq:affine-vsi-metric},
		and is therefore VSI.
		
		The dimension of the parameter space is
		\[
		\dim\mathcal{F}_n
		=\sum_{k=1}^{n}k^2
		=\frac{n(n+1)(2n+1)}6.
		\]
	\end{proof}
	
	\subsection{The quotient by grading-preserving automorphisms}
	
	The parameter space $\mathcal F_n$ is not itself a moduli space.
	Let $\operatorname{Aut}_{\mathrm{gr}}(\an)$ denote the group of
	automorphisms preserving each homogeneous component of the natural grading.
	
	\begin{theorem}\label{thm:graded-moduli}
		For every $n\geq1$,
		\[
		\operatorname{Aut}_{\mathrm{gr}}(\an)\simeq(\R^\times)^n.
		\]
		Its pullback action on $\mathcal F_n$ is free and proper. The quotient
		$\mathcal M_n^{\mathrm{gr}}=\mathcal F_n/\operatorname{Aut}_{\mathrm{gr}}(\an)$
		is a smooth manifold of dimension
		\[
		\dim\mathcal M_n^{\mathrm{gr}}
		=\frac{n(n+1)(2n+1)}6-n
		=\frac{n(n-1)(2n+5)}6.
		\]
	\end{theorem}
	\begin{proof}
		Preservation of the grading is equivalent to commuting with $\ad_{H_{\mathrm{gr}}}$.
		Since the center is zero, this is equivalent to $\Phi(H_{\mathrm{gr}})=H_{\mathrm{gr}}$.
		By \eqref{eq:full-aut-affine}, and since the matrix part of $H_{\mathrm{gr}}$ is
		invertible with distinct eigenvalues, this requires $w=0$ and $P$ diagonal.
		Write $P=\operatorname{diag}(p_1,\ldots,p_n)$, and put $p_{n+1}=1$.
		Then $\Phi_{P,0}(E_{ij})=(p_i/p_j)E_{ij}$.
		
		Use the bases $(E_{ii})_{i=1}^n$ of $\mathfrak a_n^0$ and
		$(E_{j,j+1})_{j=1}^n$ of $\mathfrak a_n^1$. The matrix
		\[
		C(g)=(g(E_{ii},E_{j,j+1}))_{i,j=1}^n
		\]
		is invertible and satisfies the transformation law
		\[
		C(\Phi_{P,0}^*g)=C(g)\operatorname{diag}(p_1/p_2,\ldots,p_n/p_{n+1}).
		\]
		These $n$ characters
		are independent and identify the diagonal group with $(\R^\times)^n$.
		Thus a stabilizer element must be the identity, proving freeness.
		
		For properness, suppose $g_j\to g$ and $\Phi_j^*g_j\to h$ in $\mathcal F_n$.
		Then
		\[
		C(g_j)^{-1}C(\Phi_j^*g_j)\longrightarrow C(g)^{-1}C(h).
		\]
		The left side is an invertible diagonal matrix whose diagonal entries
		are the above characters of $\Phi_j$. The limit is also invertible and
		diagonal, so all characters converge in $\R^\times$. Their inverse
		parametrization $p_i=\prod_{k=i}^n(p_k/p_{k+1})$ shows that $\Phi_j$
		converges in the grading-preserving group. This sequential criterion
		proves properness. The smooth quotient theorem for free proper actions
		and Corollary~\ref{cor:family-vsi} give the claimed dimension.
	\end{proof}
	
	\begin{remark}
		A concrete slice for the positive diagonal subgroup is obtained by
		normalizing each column of $C(g)$ to Euclidean norm one. The remaining
		finite sign group acts by the corresponding diagonal automorphisms;
		dividing the slice by that group gives $\mathcal M_n^{\mathrm{gr}}$.
		Theorem~\ref{thm:conformal-classification} implies that every metric
		admitting a nontrivial conformal derivation has an automorphism-equivalent
		representative in $\mathcal F_n$. However, the quotient above concerns
		only grading-preserving automorphisms; further identifications under
		the full automorphism group have not been determined. In particular,
		its dimension is not asserted to be that of the full moduli space.
	\end{remark}
	
	\section{Left-invariant Kundt structures on affine Lie groups}
	\label{sec:kundt}
	
	In this section, we investigate left-invariant Kundt
	structures on affine Lie groups. Our approach relies
	on the algebraic characterization of Kundt Lie groups
	and on the classification of codimension-one
	subalgebras of affine Lie algebras.
	
	\subsection{Geometric preliminaries}
	
	Let $(G,g)$ be a Lorentzian Lie group with Lie algebra
	$\mathfrak{g}$, and denote by $\nabla$ the Levi-Civita
	connection associated with $g$.
	
	\begin{Def}
		A Lorentzian manifold $(M,g)$ is called a Kundt
		manifold if it admits a nowhere vanishing null
		geodesic vector field whose expansion, shear,
		and twist vanish.
	\end{Def}
	
	Following Boucetta, Meliani and Zeghib
	\cite[Section~3, Proposition~3.1 and Definition~3.1]{BoucettaMelianiZeghib2022},
	we distinguish a Kundt Lie group from a locally Kundt Lie group.
	The former requires an affinely parametrized null geodesic field
	which is itself left-invariant.
	
	\begin{Def}
		A Lorentzian Lie group $(G,g)$ is called a Kundt
		Lie group if there exists a nonzero left-invariant
		vector field $e$ satisfying
		\[
		g(e,e)=0,\qquad \nabla_e e=0,
		\]
		and
		\[
		\nabla_xe\in\mathbb{R}e
		\qquad\text{for every }x\in e^\perp.
		\]
		The null line $\mathbb{R}e$ is called a Kundt
		direction.
	\end{Def}
	
	\begin{remark}\label{rem:local-kundt-distinction}
		If one retains only $g(e,e)=0$ and
		$\nabla_xe\in\R e$ for every $x\in e^\perp$, then, since
		$e\in e^\perp$, one already has $\nabla_e e=\lambda e$
		for some constant $\lambda\in\R$. This is the weaker notion of
		a locally Kundt Lie group in the terminology of
		\cite{BoucettaMelianiZeghib2022}. A local rescaling $\widetilde e=fe$,
		with $f$ nowhere zero and $e(f)=-\lambda f$, gives
		$\nabla_{\widetilde e}\widetilde e=0$ and preserves the recurrence
		condition on $e^\perp$. However, such a rescaling need not be
		left-invariant: a constant nonzero rescaling cannot eliminate
		a nonzero $\lambda$. Throughout this section, a Kundt Lie group
		and a Kundt pair refer to the stronger, affinely parametrized
		left-invariant notion of \cite{BoucettaMelianiZeghib2022}.
	\end{remark}
	
	Recall that the Levi-Civita product of a
	Lorentzian Lie algebra $(\mathfrak{g},g)$
	is determined by the Koszul formula
	\[2g(\nabla_xy,z)=g([x,y],z)+g([z,x],y)+g([z,y],x).
	\]
	
	\begin{Def}
		A Kundt pair on a Lie algebra $\mathfrak{g}$
		is a pair $(g,\mathfrak{h})$, where $g$ is a
		Lorentzian scalar product and $\mathfrak{h}$
		is a degenerate codimension-one Lie subalgebra
		satisfying
		\[
		\nabla_{\mathfrak{h}}\mathfrak{h}
		\subseteq\mathfrak{h},
		\qquad
		\nabla_e e=0,
		\]
		where $e$ is a generator of $\mathfrak{h}^\perp$.
	\end{Def}
	
	\subsection{An algebraic characterization of Kundt pairs}
	
	\begin{pro}\label{prop:kundt-characterization}
		Let $(\mathfrak{g},g)$ be a Lorentzian Lie algebra
		and let $e\in\mathfrak{g}$ be a nonzero null vector.
		Set $\mathfrak{h}=e^\perp$.
		
		The following assertions are equivalent:
		\begin{enumerate}
			\item The vector $e$ determines a left-invariant
			Kundt structure.
			\item The subspace $\mathfrak{h}$ is a Lie subalgebra
			satisfying
			\[
			\nabla_{\mathfrak{h}}\mathfrak{h}
			\subseteq\mathfrak{h},
			\qquad \nabla_e e=0.
			\]
			\item The subspace $\mathfrak{h}$ is a Lie subalgebra
			and
			\begin{equation}\label{eq:kundt-algebraic}
				\begin{cases}
					g([e,x],y)+g(x,[e,y])=0,
					&x,y\in\mathfrak{h},\\
					g([e,z],e)=0,
					&z\in\mathfrak{g}.
				\end{cases}
			\end{equation}
		\end{enumerate}
	\end{pro}
	
	\begin{proof}
		By metric compatibility,
		\[
		g(\nabla_xy,e)=-g(y,\nabla_xe).
		\]
		Consequently,
		\[
		\nabla_{\mathfrak{h}}\mathfrak{h}
		\subseteq\mathfrak{h}
		\quad\Longleftrightarrow\quad
		\nabla_xe\in\mathbb{R}e
		\]
		for every $x\in\mathfrak{h}$.
		
		Since the Levi-Civita connection is torsion-free,
		stability under the Levi-Civita product implies
		that $\mathfrak{h}$ is a Lie subalgebra.
		
		Assuming that $\mathfrak{h}$ is a Lie subalgebra,
		the Koszul formula yields
		\[
		2g(\nabla_xy,e)
		=g([e,x],y)+g([e,y],x)
		\]
		for all $x,y\in\mathfrak{h}$.
		
		Furthermore,
		\[
		g(\nabla_e e,z)=-g([e,z],e).
		\]
		The equivalence follows.
	\end{proof}
	
	\subsection{Codimension-one subalgebras of affine Lie algebras}
	
	Recall that
	\[
	\mathfrak{a}_n
	=\mathfrak{gl}(n,\mathbb{R})\ltimes V,
	\qquad V=\mathbb{R}^n.
	\]
	
	\begin{pro}\label{prop:codim-one-affine}
		For every integer $n\geq2$, every codimension-one
		Lie subalgebra $\mathfrak{h}$ of $\mathfrak{a}_n$
		contains the translation ideal $V$.
		
		More precisely,
		\[
		\mathfrak{h}=\mathfrak{b}\ltimes V,
		\]
		where $\mathfrak{b}$ is a codimension-one
		Lie subalgebra of $\mathfrak{gl}(n,\mathbb{R})$.
	\end{pro}
	
	\begin{proof}
		Consider the canonical projection
		\[
		p:\mathfrak{a}_n\longrightarrow
		\mathfrak{gl}(n,\mathbb{R}).
		\]
		
		Since $\mathfrak{h}$ has codimension one,
		we have either
		\[
		\dim(\mathfrak{h}\cap V)=n
		\]
		or
		\[
		\dim(\mathfrak{h}\cap V)=n-1.
		\]
		
		In the latter case, a dimension argument gives
		\[
		p(\mathfrak{h})=\mathfrak{gl}(n,\mathbb{R}).
		\]
		Moreover, $\mathfrak{h}\cap V$ is invariant under
		the action of $p(\mathfrak{h})$.
		
		This contradicts the irreducibility of the standard
		$\mathfrak{gl}(n,\mathbb{R})$-module $V$.
		
		Therefore, $V\subseteq\mathfrak{h}$, and the result
		follows by passing to the quotient by $V$.
	\end{proof}
	
	\begin{pro}\label{prop:codim-one-classification}
		Up to Lie algebra automorphisms, the codimension-one
		subalgebras of $\mathfrak{a}_n$, for $n\geq2$,
		are the following:
		\begin{enumerate}
			\item For $n\geq3$,
			\[
			\mathfrak{h}_n
			=\mathfrak{sl}(n,\mathbb{R})\ltimes V.
			\]
			\item For $n=2$,
			\[
			\mathfrak{h}_I
			=\mathfrak{sl}(2,\mathbb{R})\ltimes\mathbb{R}^2,
			\]
			and
			\[
			\mathfrak{h}_{II}
			=\mathfrak{b}_2\ltimes\mathbb{R}^2,
			\]
			where $\mathfrak{b}_2$ denotes the Lie algebra
			of upper triangular $2\times2$ real matrices.
		\end{enumerate}
	\end{pro}
	
	\begin{proof}
		By Proposition \ref{prop:codim-one-affine}, it
		suffices to classify the codimension-one
		subalgebras $\mathfrak{b}$ of
		$\mathfrak{gl}(n,\mathbb{R})$.
		
		Suppose first that $\mathfrak{b}$ does not contain
		the center $\mathbb{R}I_n$.
		
		Then $\mathfrak{b}$ is the graph of a linear map
		\[
		f:\mathfrak{sl}(n,\mathbb{R})
		\longrightarrow\mathbb{R}
		\]
		satisfying
		\[
		f([X,Y])=0.
		\]
		Since $\mathfrak{sl}(n,\mathbb{R})$ is perfect,
		we obtain $f=0$. Hence
		\[
		\mathfrak{b}=\mathfrak{sl}(n,\mathbb{R}).
		\]
		
		Suppose now that $\mathfrak{b}$ contains the center.
		Then
		\[
		\mathfrak{b}=\mathbb{R}I_n\oplus\mathfrak{q},
		\]
		where $\mathfrak{q}$ is a codimension-one
		subalgebra of $\mathfrak{sl}(n,\mathbb{R})$.
		
		Let $\kappa$ denote the Killing form and write
		\[
		\mathfrak{q}^{\perp_\kappa}=\mathbb{R}Z,
		\qquad Z\neq0.
		\]
		By invariance of the Killing form,
		\[
		[\mathfrak{q},Z]\subseteq\mathbb{R}Z.
		\]
		Choose a one-dimensional complement $\R Y$ to $\mathfrak q$ in
		$\mathfrak{sl}(n,\R)$. Then
		\[
		\ad_Z(\mathfrak{sl}(n,\R))
		\subseteq \R Z+\R[Z,Y],
		\qquad \operatorname{rank}(\ad_Z)\leq2.
		\]
		
		On the other hand, for any nonzero
		$Z\in\mathfrak{sl}(n,\mathbb{R})$,
		\[
		\operatorname{rank}(\operatorname{ad}_Z)
		\geq2(n-1).
		\]
		Indeed, after complexification, the Jordan normal
		form shows that the centralizer of a nonscalar
		$n\times n$ matrix has dimension at most
		$(n-1)^2+1$ in $\mathfrak{gl}(n,\mathbb{C})$.
		
		Thus $n\geq3$ is impossible.
		
		For $n=2$, every two-dimensional subalgebra of
		$\mathfrak{sl}(2,\mathbb{R})$ is conjugate to
		the standard Borel subalgebra. This yields
		the second possibility.
	\end{proof}
	
	\subsection{Kundt pairs associated with codimension-one ideals}
	
	\begin{pro}\label{prop:kundt-ideal}
		Let $\mathfrak{h}$ be a codimension-one ideal
		of a real Lie algebra $\mathfrak{g}$.
		
		The following assertions are equivalent:
		\begin{enumerate}
			\item There exists a Lorentzian scalar product $g$
			such that $(g,\mathfrak{h})$ is a Kundt pair.
			\item There exists $e\in\mathfrak{h}\setminus\{0\}$
			such that the induced endomorphism
			\[
			\overline{\operatorname{ad}}_e:
			\mathfrak{h}/\mathbb{R}e
			\longrightarrow
			\mathfrak{h}/\mathbb{R}e
			\]
			is skew-symmetric with respect to some
			positive-definite scalar product.
			\item There exists $e\in\mathfrak{h}\setminus\{0\}$
			such that $\overline{\operatorname{ad}}_e$
			is diagonalizable over $\mathbb{C}$ and
			\[
			\operatorname{Spec}
			(\overline{\operatorname{ad}}_e)
			\subseteq i\mathbb{R}.
			\]
		\end{enumerate}
	\end{pro}
	
	\begin{proof}
		Suppose that $(g,\mathfrak{h})$ is a Kundt pair
		and write $\mathfrak{h}^\perp=\mathbb{R}e$.
		The metric induces a positive-definite scalar
		product on $\mathfrak{h}/\mathbb{R}e$.
		
		By Proposition \ref{prop:kundt-characterization},
		the endomorphism $\overline{\operatorname{ad}}_e$
		is skew-symmetric with respect to this scalar
		product.
		
		Conversely, suppose that the second condition
		holds. Choose a decomposition
		\[
		\mathfrak{g}
		=\mathbb{R}e\oplus W\oplus\mathbb{R}t,
		\qquad
		\mathfrak{h}=\mathbb{R}e\oplus W.
		\]
		
		Let $q$ be the positive-definite scalar product
		on $W$ induced by the scalar product on
		$\mathfrak{h}/\mathbb{R}e$.
		
		Define a Lorentzian scalar product $g$ by
		\[
		g(e,t)=1,\qquad g|_{W\times W}=q,
		\]
		and set all the remaining pairings equal to zero.
		
		Then $\mathfrak{h}=e^\perp$, and skew-symmetry
		of $\overline{\operatorname{ad}}_e$ implies
		\[
		\nabla_{\mathfrak{h}}\mathfrak{h}
		\subseteq\mathfrak{h}.
		\]
		
		Since $\mathfrak{h}$ is an ideal,
		\[
		[e,\mathfrak{g}]\subseteq\mathfrak{h}=e^\perp.
		\]
		Hence $\nabla_e e=0$, and $(g,\mathfrak{h})$
		is a Kundt pair.
		
		The equivalence between the second and third
		assertions follows from the standard spectral
		characterization of endomorphisms that are
		skew-symmetric with respect to some
		positive-definite scalar product.
	\end{proof}
	
	\subsection{Existence of Kundt structures on affine Lie groups}
	
	\begin{theorem}\label{thm:kundt-existence}
		For every positive integer $n$, the affine Lie group
		$\operatorname{Aff}(\mathbb{R}^n)$ admits a
		left-invariant Kundt structure.
		
		Moreover, for $n\geq2$, such a structure can be
		constructed from any nonzero skew-symmetric
		matrix $J\in\mathfrak{so}(n)$.
	\end{theorem}
	
	\begin{proof}
		Suppose that $n\geq2$ and consider the derived ideal
		\[
		\mathfrak{h}_n
		=[\mathfrak{a}_n,\mathfrak{a}_n]
		=\mathfrak{sl}(n,\mathbb{R})\ltimes V.
		\]
		It has codimension one.
		
		Let $J\in\mathfrak{so}(n)$ be nonzero and set
		\[
		e=(J,0).
		\]
		
		Consider the positive-definite scalar product
		on $\mathfrak{h}_n$ defined by
		\[
		q((A,u),(B,v))
		=\operatorname{tr}(A^TB)+u^Tv.
		\]
		
		Since
		\[
		\operatorname{ad}_e(A,u)=([J,A],Ju)
		\]
		and $J^T=-J$, we have
		\[
		q(\operatorname{ad}_e x,y)
		+q(x,\operatorname{ad}_e y)=0.
		\]
		
		Since $\operatorname{ad}_e e=0$, the $q$-orthogonal complement
		of $\R e$ in $\mathfrak h_n$ is $\operatorname{ad}_e$-invariant.
		Identifying $\mathfrak h_n/\R e$ with this complement gives a
		positive-definite scalar product on the quotient for which
		$\overline{\operatorname{ad}}_e$ is skew-symmetric.
		
		Proposition \ref{prop:kundt-ideal} yields a
		Kundt metric of signature
		\[
		(n(n+1)-1,1).
		\]
		
		For $n=1$, consider a basis $(t,v)$ of
		$\mathfrak{aff}(\mathbb{R})$ satisfying
		$[t,v]=v$ and define
		\[
		g(t,t)=g(v,v)=0,\qquad g(t,v)=1.
		\]
		The vector $v$ is null and satisfies $\nabla_vv=0$ and $v^\perp=\mathbb{R}v$, so the corresponding metric is Kundt.
	\end{proof}
	
	\subsection{Characterization of Kundt directions}
	
	We now characterize all possible Kundt directions
	associated with the derived ideal.
	
	\begin{theorem}\label{thm:kundt-directions}
		Let $n\geq2$ and let
		\[
		e=(A,u)\in\mathfrak{h}_n\setminus\{0\},
		\qquad
		\mathfrak{h}_n=\mathfrak{sl}(n,\mathbb{R})\ltimes V.
		\]
		
		The following assertions are equivalent:
		\begin{enumerate}
			\item There exists a Kundt pair $(g,\mathfrak{h}_n)$
			satisfying
			\[
			\mathfrak{h}_n^\perp=\mathbb{R}e.
			\]
			\item The matrix $A$ is nonzero, diagonalizable
			over $\mathbb{C}$, and satisfies
			\[
			\operatorname{Spec}(A)\subseteq i\mathbb{R},
			\qquad u\in\operatorname{Im}A.
			\]
			\item There exists an automorphism
			$\Phi\in\operatorname{Aut}(\mathfrak{a}_n)$
			such that
			\[
			\Phi(e)=(J,0),
			\qquad
			J\in\mathfrak{so}(n)\setminus\{0\}.
			\]
		\end{enumerate}
	\end{theorem}
	
	\begin{proof}
		Assume that the first assertion holds.
		
		By Proposition \ref{prop:kundt-ideal},
		$\overline{\operatorname{ad}}_e$ is
		diagonalizable over $\mathbb{C}$ and has
		purely imaginary spectrum.
		
		Suppose first that $A=0$. Then $e=(0,u)$ and
		\[
		\operatorname{ad}_e(B,v)=(0,-Bu).
		\]
		In particular,
		\[
		\operatorname{ad}_e^2=0.
		\]
		The induced endomorphism
		$\overline{\operatorname{ad}}_e$ is both
		nilpotent and semisimple, and hence vanishes.
		
		It follows that
		\[
		Bu\in\mathbb{R}u
		\qquad
		\text{for every }B\in\mathfrak{sl}(n,\mathbb{R}),
		\]
		contrary to the irreducibility of the standard
		module. Therefore $A\neq0$.
		
		Since $e\notin V$, the canonical map
		\[
		V\longrightarrow\mathfrak{h}_n/\mathbb{R}e
		\]
		is injective. Its image is invariant under
		$\overline{\operatorname{ad}}_e$, and the
		restriction of this endomorphism to that image
		is precisely $A$.
		
		Consequently, $A$ is diagonalizable over
		$\mathbb{C}$ and
		\[
		\operatorname{Spec}(A)\subseteq i\mathbb{R}.
		\]
		In particular,
		\[
		V=\ker A\oplus\operatorname{Im}A.
		\]
		
		Write
		\[
		u=u_0+Aw,\qquad u_0\in\ker A.
		\]
		Using the automorphism
		\[
		\Phi_{I,w}(B,v)=(B,v-Bw),
		\]
		we may assume that $u=u_0\in\ker A$.
		
		Suppose that $u_0\neq0$.
		Set
		\[
		K=\ker A,\qquad W=\operatorname{Im}A
		\]
		and consider the trace-zero endomorphism
		\[
		B=I_K\oplus
		\left(-\frac{\dim K}{\dim W}I_W\right).
		\]
		Then
		\[
		[A,B]=0,\qquad Bu_0=u_0.
		\]
		
		Therefore,
		\[
		[e,(B,0)]=(0,-u_0),
		\qquad
		[e,(0,u_0)]=0.
		\]
		Since $e\notin V$ and $u_0\neq0$, these
		identities yield a nontrivial Jordan chain
		for the zero eigenvalue of
		$\overline{\operatorname{ad}}_e$.
		
		This contradicts its semisimplicity.
		Hence $u_0=0$ and
		\[
		u\in\operatorname{Im}A.
		\]
		
		We have proved $(1)\Rightarrow(2)$.
		
		Assume now that the second assertion holds.
		Since $A$ is semisimple with purely imaginary
		spectrum, there exists $P\in GL(n,\mathbb{R})$
		such that
		\[
		PAP^{-1}=J\in\mathfrak{so}(n).
		\]
		Moreover, the translation component $u$
		can be eliminated by an affine automorphism,
		since $u\in\operatorname{Im}A$.
		
		This proves $(2)\Rightarrow(3)$.
		
		Finally, $(3)\Rightarrow(1)$ follows from
		Theorem \ref{thm:kundt-existence} by
		transporting the metric through $\Phi$.
	\end{proof}
	
	\begin{corollary}\label{cor:normal-kundt-directions}
		Up to automorphisms and multiplication by a nonzero
		scalar, every Kundt direction associated with the
		derived ideal of $\mathfrak{a}_n$ is generated by
		$(J,0)$, where
		\[
		J=\operatorname{diag}
		(J_{\lambda_1},\ldots,J_{\lambda_r},0_{n-2r}),
		\]
		with
		\[
		J_\lambda=
		\begin{pmatrix}
			0&-\lambda\\
			\lambda&0
		\end{pmatrix},
		\]
		and
		\[
		1\leq r\leq\left\lfloor\frac n2\right\rfloor,
		\qquad
		1=\lambda_1\leq\cdots\leq\lambda_r.
		\]
	\end{corollary}
	
	\begin{proof}
		This follows from Theorem \ref{thm:kundt-directions}
		and the real normal form of skew-symmetric matrices.
		Since a Kundt direction is a line, we may normalize
		the smallest positive frequency to one.
	\end{proof}
	
	\subsection{The exceptional six-dimensional case}
	
	For $n=2$, Proposition
	\ref{prop:codim-one-classification} shows that
	there is an additional codimension-one subalgebra,
	namely
	\[
	\mathfrak{h}_{II}=\mathfrak{b}_2\ltimes\mathbb{R}^2.
	\]
	
	\begin{pro}\label{prop:kundt-triangular}
		Let
		\[
		\mathfrak{h}_{II}=\mathfrak{b}_2\ltimes\mathbb{R}^2
		\subseteq\mathfrak{a}_2.
		\]
		Then a nonzero vector $e\in\mathfrak{h}_{II}$
		determines a Kundt direction associated with
		$\mathfrak{h}_{II}$ if and only if
		\[
		\mathbb{R}e=\mathbb{R}P,
		\qquad
		P=(0,(1,0)^T).
		\]
		
		Furthermore, every Lorentzian scalar product $g$
		satisfying
		\[
		P^\perp=\mathfrak{h}_{II}
		\]
		defines a Kundt pair $(g,\mathfrak{h}_{II})$.
	\end{pro}
	
	\begin{proof}
		Suppose that $e=(A,u)$ determines a Kundt direction.
		
		If $A\neq0$, the translation ideal $V$ embeds
		into $\mathfrak{h}_{II}/\mathbb{R}e$ as an
		invariant subspace, on which
		$\overline{\operatorname{ad}}_e$ acts as $A$.
		
		By Proposition \ref{prop:kundt-characterization},
		$A$ must be diagonalizable over $\mathbb{C}$
		and have purely imaginary spectrum.
		
		However, $A$ is a real upper triangular matrix
		and hence all its eigenvalues are real.
		Consequently, $A=0$, a contradiction.
		
		Thus $e=(0,u)$.
		
		Since $\operatorname{ad}_e^2=0$, the induced
		skew-symmetric endomorphism on
		$\mathfrak{h}_{II}/\mathbb{R}e$ must vanish.
		Equivalently,
		\[
		\mathfrak{b}_2u\subseteq\mathbb{R}u.
		\]
		
		The only line of $\mathbb{R}^2$ invariant under
		all upper triangular matrices is
		$\mathbb{R}(1,0)^T$.
		This proves the necessity.
		
		Conversely, for $P=(0,(1,0)^T)$, we have
		\[
		[P,\mathfrak{h}_{II}]\subseteq\mathbb{R}P
		\]
		and
		\[
		[P,\mathfrak{a}_2]\subseteq V
		\subseteq\mathfrak{h}_{II}.
		\]
		
		Therefore, any Lorentzian scalar product satisfying
		$P^\perp=\mathfrak{h}_{II}$ satisfies the
		conditions of Proposition
		\ref{prop:kundt-characterization}.
	\end{proof}
	
	\subsection{Explicit six-dimensional examples}
	
	Consider the basis
	\[
	\mathcal{B}=(J,H,S,P,Q,t)
	\]
	of $\mathfrak{a}_2$, where
	\[
	\begin{aligned}
		J&=E_{12}-E_{21},&
		H&=E_{11}-E_{22},\\
		S&=E_{12}+E_{21},&
		t&=I_2,
	\end{aligned}
	\]
	and
	\[
	P=(0,(1,0)^T),\qquad
	Q=(0,(0,1)^T).
	\]
	
	\begin{example}
		The Lorentzian scalar product whose Gram matrix
		in the basis $\mathcal{B}$ is
		\[
		G_I=
		\begin{pmatrix}
			0&0&0&0&0&1\\
			0&1&0&0&0&0\\
			0&0&1&0&0&0\\
			0&0&0&1&0&0\\
			0&0&0&0&1&0\\
			1&0&0&0&0&0
		\end{pmatrix}
		\]
		defines a Kundt pair with
		\[
		\mathfrak{h}_I
		=\operatorname{span}(J,H,S,P,Q),
		\qquad
		\mathfrak{h}_I^\perp=\mathbb{R}J.
		\]
	\end{example}
	
	\begin{example}
		Consider the basis
		\[
		\mathcal{B}'=(P,H,E_{12},t,Q,E_{21}).
		\]
		The Lorentzian scalar product whose Gram matrix
		in this basis is
		\[
		G_{II}=
		\begin{pmatrix}
			0&0&0&0&0&1\\
			0&1&0&0&0&0\\
			0&0&1&0&0&0\\
			0&0&0&1&0&0\\
			0&0&0&0&1&0\\
			1&0&0&0&0&0
		\end{pmatrix}
		\]
		defines a Kundt pair with
		\[
		\mathfrak{h}_{II}
		=\operatorname{span}(P,H,E_{12},t,Q),
		\qquad
		\mathfrak{h}_{II}^\perp=\mathbb{R}P.
		\]
	\end{example}
	
	These two Kundt pairs are not equivalent under
	Lie algebra automorphisms. Indeed,
	$\mathfrak{h}_I$ is the derived ideal of
	$\mathfrak{a}_2$, whereas $\mathfrak{h}_{II}$
	is not an ideal.
	
	Moreover, the Kundt direction of the second
	pair lies in the nilradical, unlike that of
	the first pair.
	
	\subsection{Synthesis theorem}
	
	\begin{theorem}\label{thm:kundt-synthesis}
		Let $n\geq2$. Up to Lie algebra automorphisms,
		every Kundt pair $(g,\mathfrak{h})$ on
		$\mathfrak{aff}(\mathbb{R}^n)$ belongs to
		one of the following types:
		
		\medskip
		\noindent
		\textbf{Type I (elliptic type).}
		For every $n\geq2$,
		\[
		\mathfrak{h}
		=\mathfrak{sl}(n,\mathbb{R})\ltimes\mathbb{R}^n,
		\qquad
		\mathfrak{h}^\perp=\mathbb{R}(J,0),
		\]
		where
		\[
		J\in\mathfrak{so}(n)\setminus\{0\}.
		\]
		The positive-definite scalar product induced by
		$g$ on $\mathfrak{h}/\mathfrak{h}^\perp$
		makes the induced endomorphism
		$\overline{\operatorname{ad}}_{(J,0)}$
		skew-symmetric.
		
		\medskip
		\noindent
		\textbf{Type II (translation type).}
		This type occurs only for $n=2$, with
		\[
		\mathfrak{h}=\mathfrak{b}_2\ltimes\mathbb{R}^2,
		\qquad
		\mathfrak{h}^\perp=\mathbb{R}(0,(1,0)^T).
		\]
		
		In this case, every Lorentzian scalar product
		having the prescribed orthogonal hyperplane
		defines a Kundt pair.
		
		Conversely, every pair satisfying the above
		conditions is a Kundt pair.
	\end{theorem}
	
	\begin{proof}
		The result follows from Proposition
		\ref{prop:codim-one-classification},
		Theorem \ref{thm:kundt-directions}, and
		Proposition \ref{prop:kundt-triangular}.
	\end{proof}
	
	\begin{remark}
		Theorem \ref{thm:kundt-synthesis} classifies
		the admissible Kundt hyperplanes and directions.
		
		The classification of the corresponding
		Lorentzian scalar products up to automorphisms
		preserving these data is a separate problem.
	\end{remark}
	
	\begin{remark}[Locally Kundt directions on affine Lie algebras]
		\label{rem:local-kundt-affine}
		In fact, on $\mathfrak a_n$ for $n\geq2$, the weaker condition
		$\nabla_xe\in\R e$ for every $x\in e^\perp$ already implies
		$\nabla_e e=0$ for the same left-invariant null generator $e$.
		To see this, set $\mathfrak h=e^\perp$. By the proof of
		Proposition~\ref{prop:kundt-characterization}, $\mathfrak h$ is a
		codimension-one Lie subalgebra and $\overline{\operatorname{ad}}_e$
		is skew-symmetric for the positive-definite metric on
		$\mathfrak h/\R e$. Proposition~\ref{prop:codim-one-classification}
		gives two possibilities up to automorphisms.
		If $\mathfrak h=\mathfrak h_n$ is the derived ideal, then
		$[e,\mathfrak a_n]\subseteq\mathfrak h$. In the exceptional
		case $n=2$, $\mathfrak h=\mathfrak h_{II}$, the necessity argument
		in Proposition~\ref{prop:kundt-triangular} uses only the
		skew-symmetry of $\overline{\operatorname{ad}}_e$ and therefore
		still gives $e\in\R P$. Again
		$[e,\mathfrak a_2]\subseteq V\subseteq\mathfrak h$.
		In both cases, the Koszul identity
		$g(\nabla_e e,z)=-g([e,z],e)$ yields $\nabla_e e=0$.
		Thus the synthesis theorem also covers all locally Kundt
		left-invariant null directions for $n\geq2$.
		This assertion does not extend to $n=1$: with the flat
		Lorentzian metric described at the end of Section~\ref{sec:flat},
		the generator $e_1$ satisfies $\nabla_{e_1}e_1=-e_1$ and
		$e_1^\perp=\R e_1$.
	\end{remark}
	
	\subsection{Non-existence of Lorentzian VSI metrics}
	
	We connect the Kundt classification to the VSI property. By
	\cite[Theorem~1, Eqs.~(1)--(2)]{ColeyEtAl2004}, a Lorentzian manifold
	is VSI precisely when it admits a geodesic aligned null direction for
	which the Riemann tensor has strictly negative boost order and the
	symmetric and antisymmetric optical matrices $S_{ij}$ and $A_{ij}$
	vanish. Here $S_{ij}=0$ is stronger than merely zero scalar expansion:
	the optical matrix decomposes as $L_{ij}=S_{ij}+A_{ij}$ and the
	expansion and shear are respectively
	$\theta=\operatorname{tr}(S)/(N-2)$ and
	$\sigma_{ij}=S_{ij}-\theta\delta_{ij}$; see
	\cite[Eqs.~(16)--(18)]{ColeyEtAl2004}. Equivalently, the congruence
	is geodesic and has zero expansion, shear and twist. This Kundt
	formulation is restated in \cite[Section~1, Eqs.~(1)--(2)]{CFHP2006},
	where explicit local metric forms are derived. We use the necessary
	direction of the theorem. The next two lemmas isolate the steps needed
	for Theorem~\ref{thm:no-lorentz-vsi}: first, the nonzero curvature
	determines a unique aligned null line, making it left-invariant; second,
	the induced transverse Riemannian connection and curvature descend to
	a local quotient. The VSI condition then forces that quotient to be flat.
	
	\begin{Lem}\label{lem:invariant-vsi-line}
		Let $(G,g)$ be a Lie group with a non-flat left-invariant Lorentzian
		VSI metric. Then it has a left-invariant nonzero null field $e$ such that
		$\nabla_xe\in\R e$ for $x\in e^\perp$. Moreover, at every point,
		\begin{equation}\label{eq:screen-curvature-zero}
			g(R(x,y)z,w)=0\qquad(x,y,z,w\in e^\perp).
		\end{equation}
	\end{Lem}
	\begin{proof}
		By left invariance, the curvature tensor is nonzero at every point.
		The VSI theorem provides a Kundt null line at each point relative to
		which all nonnegative boost-weight components of the covariant
		curvature tensor vanish. Recall that this condition is intrinsic to
		the null line: a change of adapted null frame is a composition of a
		boost, an orthogonal change of the screen basis, and a null rotation
		fixing that line. The first two preserve the boost weights, and a null
		rotation fixing the distinguished null vector can only express a
		component of given boost weight in terms of components of that weight
		or higher. Thus vanishing of all nonnegative weights is preserved.
		
		The line is unique whenever the curvature tensor is nonzero. Indeed,
		if two distinct null lines had the property, they could be represented
		by the two null vectors $\ell,k$ of a single null frame, normalized by
		$g(\ell,k)=1$. This is possible since two distinct null lines in
		Lorentzian signature cannot be orthogonal. Interchanging $\ell$ and $k$
		reverses all boost weights. The two conditions would force the vanishing
		of every curvature component, a contradiction.
		
		Left translations are isometries, hence preserve the unique line.
		Choose a nonzero vector on it at the identity and extend by left
		translations to a field $e$. The vanishing optical matrix implies that
		$g(\nabla_x e,y)=0$ for screen vectors $x,y$. Since $e$ is null,
		$g(\nabla_x e,e)=0$, and the geodesic condition implies
		$\nabla_e e\in\R e$. Together these facts give
		$\nabla_xe\in\R e$ for all $x\in e^\perp$; the property is unchanged
		by rescaling a local nonzero generator of the line. In an adapted frame,
		$e^\perp$ is spanned by $\ell$ and the screen vectors, which have boost
		weights $1$ and $0$ respectively for the boost
		$\ell\mapsto s\ell$, $k\mapsto s^{-1}k$. Consequently every curvature
		component with all arguments in $e^\perp$ has nonnegative weight and
		vanishes. This proves \eqref{eq:screen-curvature-zero}.
	\end{proof}
	
	\begin{Lem}\label{lem:transverse-curvature}
		Let $(\mathfrak g,g)$ be Lorentzian with a nonzero null vector $e$ such
		that $\nabla_xe\in\R e$ for every $x\in\mathfrak h=e^\perp$. Let $H_0$
		be a connected Lie group with Lie algebra $\mathfrak h$, and let $L$
		be the local one-parameter subgroup generated by $e$. The local
		homogeneous quotient $H_0/L$ carries an $H_0$-invariant Riemannian metric
		$q$ induced by $g|_{\mathfrak h}$. For the local projection $\pi$ and
		projectable vector fields $X,Y,Z,W$ tangent to $H_0$,
		\begin{equation}\label{eq:transverse-curvature}
			q(R^q(\pi_*X,\pi_*Y)\pi_*Z,\pi_*W)
			=g(R(X,Y)Z,W),
		\end{equation}
		where the right side is evaluated on a local leaf of the distribution
		$e^\perp$ in the ambient Lie group. In particular, condition
		\eqref{eq:screen-curvature-zero} implies that $q$ is flat.
	\end{Lem}
	\begin{proof}
		\emph{Step 1: descent of the metric.}
		The argument in Proposition~\ref{prop:kundt-characterization} shows
		that $\mathfrak h$ is a Lie subalgebra and is stable under the
		Levi-Civita product. Moreover, $\ad_e$ induces a skew-adjoint map on
		$\mathfrak h/\R e$, by the Koszul formula: for $x,y\in\mathfrak h$,
		$g([e,x],y)+g(x,[e,y])=2g(\nabla_x y,e)=0$.
		The left-invariant distribution $e^\perp$ is autoparallel for the
		ambient Levi-Civita connection: $\nabla_XY\in\Gamma(e^\perp)$ for all
		$X,Y\in\Gamma(e^\perp)$, since
		$g(\nabla_XY,e)=-g(Y,\nabla_Xe)=0$.
		The
		restriction of $g$ has radical spanned by the left-invariant field $e$.
		The relation $\nabla_Xe\in\R e$ on each leaf gives
		$(\mathcal L_e g)(X,Y)=0$ for tangent $X,Y$. Thus the restricted metric
		is basic for the local foliation generated by $e$ and descends to a
		positive-definite metric on a local quotient by its flow. On the leaf
		through the identity, that flow is right multiplication by $\exp(te)$;
		the local quotient is $H_0/L$. Left translations preserve both the
		metric and the foliation, so the quotient metric is locally homogeneous.
		Only a local quotient is required; no closedness of $L$ is assumed.
		
		\emph{Step 2: descent of the connection.}
		Here a tangent vector field $X$ is projectable if
		$[e,X]\in\Gamma(\R e)$. In particular, right-invariant vector fields
		on $H_0$ commute with the left-invariant field $e$ and are projectable,
		whereas left-invariant vector fields need not be projectable. We use
		arbitrary projectable local lifts, not necessarily invariant fields.
		For projectable tangent fields $X,Y,Z$, the ambient Koszul formula
		restricted to the leaf contains only pairings of tangent fields and
		their Lie brackets. Each term is the pullback of the corresponding
		term in the Koszul formula for $q$. It follows that the class of
		$\nabla_XY$ modulo the radical is projectable and equals
		$\nabla^q_{\pi_*X}\pi_*Y$. Replacing a lift by a multiple of $e$ does
		not affect this class: $\nabla_X e$ is radical, and for projectable $Y$,
		$\nabla_eY=[e,Y]+\nabla_Ye$ is also radical.
		
		\emph{Step 3: curvature.}
		Since brackets of projectable tangent fields project to brackets and
		the connection descends, the class of $R(X,Y)Z$ is
		$R^q(\pi_*X,\pi_*Y)\pi_*Z$. Pairing with a projectable $W$ gives
		\eqref{eq:transverse-curvature}. If the ambient curvature vanishes
		on four arguments in $e^\perp$, then $R^q=0$ by non-degeneracy of $q$.
	\end{proof}
	
	\begin{theorem}\label{thm:no-lorentz-vsi}
		For every $n\geq2$, the affine Lie group $\Aff(\R^n)$ admits no
		left-invariant Lorentzian VSI metric.
	\end{theorem}
	\begin{proof}
		Suppose that $g$ is such a metric. By
		Theorem~\ref{thm:nonexistence-flat-affine}, it is non-flat. By
		Lemma~\ref{lem:invariant-vsi-line}, it has a left-invariant locally
		Kundt direction $\R e$. Remark~\ref{rem:local-kundt-affine} upgrades
		this to a Kundt direction, and Theorem~\ref{thm:kundt-synthesis}
		gives two possibilities for $(\mathfrak h,\R e)$. In either case,
		Lemmas~\ref{lem:invariant-vsi-line} and \ref{lem:transverse-curvature}
		give a flat Riemannian local homogeneous space $H_0/L$.
		
		\emph{Type I.} Here $\mathfrak h=\mathfrak{sl}(n,\R)\ltimes V$
		and $\R e=\R(J,0)$ with $J\in\mathfrak{so}(n)\setminus\{0\}$.
		The local action of $H_0$ on the flat quotient induces, up to the
		usual sign convention for fundamental vector fields, a Lie algebra
		homomorphism from $\mathfrak h$ to the algebra of local Euclidean
		Killing fields
		\[
		\mathfrak e(d)=\mathfrak{so}(d)\ltimes\R^d,
		\qquad d=\dim\mathfrak h-1.
		\]
		Its kernel lies in the infinitesimal isotropy $\R e$, hence its
		restriction to the simple algebra $\mathfrak{sl}(n,\R)$ is injective
		(the kernel of the restriction is an ideal of dimension at most one).
		But no such injection exists. Indeed, composing with projection
		to $\mathfrak{so}(d)$ gives a map whose kernel is either the whole
		simple algebra or zero. The first case would place the image in the
		Abelian translation ideal and force the map to vanish. The second
		would give an invariant positive-definite scalar product on
		$\mathfrak{sl}(n,\R)$, by restriction of $-\operatorname{tr}(XY)$ on
		$\mathfrak{so}(d)$. This is impossible since the adjoint action of a
		nonzero suitable real diagonal trace-zero matrix has nonzero real
		eigenvalues. Thus Type I is excluded.
		
		\emph{Type II.} Here $n=2$, $\mathfrak h=\mathfrak b_2\ltimes\R^2$
		and $\R e=\R(0,(1,0)^T)$. This line is an ideal in $\mathfrak h$,
		so the local quotient is a four-dimensional local Lie group with a
		left-invariant Riemannian metric. Write $\bar t$ for the class of
		$t=(I_2,0)$ in $\mathfrak h/\R e$. Its adjoint action is zero on
		$\mathfrak b_2$ and the identity on the one-dimensional quotient
		of the translation ideal. Therefore
		\[
		\operatorname{tr}(\ad_{\bar t})=1.
		\]
		The quotient algebra is non-unimodular, contradicting Milnor's
		characterization of flat Riemannian Lie algebras \cite{Milnor1976}.
		This excludes Type II and completes the proof.
	\end{proof}
	
	\begin{corollary}\label{cor:signature-synthesis}
		For $n\geq2$, the affine Lie group admits non-flat neutral VSI metrics
		and left-invariant Lorentzian Kundt metrics, but admits neither a left-invariant flat
		metric in any signature nor a left-invariant Lorentzian VSI metric.
		It also admits no left-invariant Riemannian VSI metric.
	\end{corollary}
	\begin{proof}
		Combine Theorems~\ref{thm:nonexistence-flat-affine},
		\ref{thm:affine-neutral-vsi}, \ref{thm:kundt-existence} and
		\ref{thm:no-lorentz-vsi}. In Riemannian signature the vanishing of
		the squared norm of the curvature tensor already implies flatness.
	\end{proof}
	
	\begin{remark}
		For $n=1$, the exceptional two-dimensional affine algebra does
		admit a flat Lorentzian metric, as shown in Section~\ref{sec:flat}.
		For $n\geq2$, the Kundt property alone is therefore strictly weaker
		than the Lorentzian VSI property on the affine groups.
	\end{remark}

	\section{Concluding remarks}
	For $n\geq2$, the existence results can be summarized as follows:
	\begin{center}
		\renewcommand{\arraystretch}{1.15}
		\begin{tabular}{@{}ll@{}}
			\hline
			Property of a left-invariant metric on $\Aff(\R^n)$ & Existence\\
			\hline
			Flat metric in any signature & No\\
			Riemannian VSI metric & No\\
			Lorentzian VSI metric & No\\
			Neutral VSI metric & Yes (necessarily non-flat)\\
			Bracket null-cone metric of non-neutral signature & No\\
			Lorentzian Kundt metric & Yes (never VSI)\\
			\hline
		\end{tabular}
	\end{center}
	The rigidity theorem identifies the conformal-derivation family up to
	automorphisms, but does not classify arbitrary VSI metrics. In particular,
	VSI metrics of non-neutral signature and index at least two are not
	excluded by the bracket null-cone obstruction alone. Their existence,
	the classification under the full automorphism group, and the curvature
	and holonomy of the constructed metrics remain open directions. The comparison with
	the algebras $\mathfrak g_{n,m}$ also raises the unrestricted flatness
	question for $n\geq2$ and $m\notin\{1,n\}$; the partial result in
	Proposition~\ref{prop:partial-flat-copies} separates the classical
	translation realization from the general problem.
	
	\appendix
	\section{Remaining orthogonal modules in the flatness obstruction}\label{app:flat}
	We complete the representation-theoretic argument of Section~\ref{sec:flat}
	by treating the configurations not ruled out directly by the general
	obstructions. All notation in this appendix is that of Section~\ref{sec:flat}.
	
	\subsection{The key configuration for \texorpdfstring{$n\geq4$}{n >= 4}}\label{ssec:key}
	
	\begin{pro}\label{prop:key}
		Let $n\geq4$ and
		\[
		E=S\oplus S^*\oplus Y,\qquad
		Y=\begin{cases}W\oplus W^* & n\geq5,\\ W\otimes M,\ \dim M=2 & n=4.\end{cases}
		\]
		Then $E$ cannot occur.
	\end{pro}
	\begin{proof}
		Note that $S$ occurs exactly once in $E$, that $E^{\mathfrak{s}}=0$, and that
		$Y$ is the orthogonal complement of the hyperbolic summand $S\oplus S^*$,
		hence $B|_Y$ is non-degenerate.
		
		\emph{Step 1: the cocycle.} Since $E^{\mathfrak{s}}=0$ we get $c(t)=0$, and
		$\Hom_{\mathfrak{s}}(S,E)=\C$ gives $c(v)=\lambda\,v$ (viewing $S\subset E$).
		By Lemma~\ref{lem:obstructions}(a), $\lambda\neq0$.
		
		\emph{Step 2: $\rho(v)w=0$ for $v,w\in S\subset E$.} As $S$ is abelian, the
		cocycle identity gives $\rho(v)c(w)=\rho(w)c(v)$, i.e.\
		$\varphi(v,w):=\rho(v)w$ is symmetric. By Lemma~\ref{lem:normal-form}(2),
		$\varphi:S\otimes S\to E$ is $\mathfrak{s}$-equivariant, so it factors
		through $\Sigma$. But $\Sigma$ is irreducible of dimension $n(n+1)/2$, which
		differs from the dimensions $n$ and $n(n-1)/2$ of the constituents of $E$.
		Hence $\varphi=0$.
		
		\emph{Step 3: $\rho|_S=0$.} Write $\rho(v)$ as a block matrix with respect
		to $E=S\oplus S^*\oplus Y$; the block $\rho_{ab}$ lies in
		$\Hom_{\mathfrak{s}}(S\otimes b,a)$ (blocks are indexed by source $b$,
		target $a$). Skew-symmetry exchanges $\rho_{ab}$ with
		$-\rho_{b^\vee a^\vee}^{\,t}$, where $S^\vee=S^*$ and $Y^\vee=Y$.
		\begin{itemize}
			\item Step 2 kills all blocks with source $S$, hence all blocks with
			target $S^*$.
			\item $S\otimes S^*=\C\oplus\mathfrak{s}$ contains neither $S$ nor any
			constituent of $Y$; hence $\rho_{S\,S^*}=0=\rho_{Y\,S^*}$, and by
			skew-symmetry $\rho_{S\,Y}=0$.
			\item For $\rho_{YY}\in\Hom_{\mathfrak{s}}(S\otimes Y,Y)$ compare charges:
			$S\otimes Y$ has charges in $\{3,-1\}$ (resp.\ $\{3\}$ for $n=4$) and
			$Y$ in $\{2,-2\}$ (resp.\ $\{2\}$). Equality forces $n\mid1$, $n\mid3$ or
			$n\mid5$; for $n\geq4$ only $n=5$ (block $S\otimes W\to W^*$)
			survives, and it vanishes by Lemma~\ref{lem:n5}.
		\end{itemize}
		Equivalently, with rows and columns ordered as $S,S^*,Y$, the first
		step kills the first column and the second row; the decomposition of
		$S\otimes S^*$ kills the remaining entries of the second column, and
		skew-adjointness then kills the upper-right entry. Only the $Y$--$Y$
		block is left, which the last charge test excludes. Thus all nine
		blocks vanish.
		
		\emph{Step 4: an invariant polynomial.} Let $F(q)=B(q_Y,q_Y)$, where $q_Y$
		is the $Y$-component of $q$; $F$ is a non-zero quadratic form.
		\begin{itemize}
			\item For $X\in\mathfrak{s}$: $K_X=\rho(X)$ preserves $Y$ and $B$, so $F$
			is invariant.
			\item For $t$: $c(t)=0$, and $\rho(t)$ commutes with $\rho(\mathfrak{s})$,
			hence preserves $Y$ (a sum of isotypic components); being skew, it
			preserves $B|_Y$.
			\item For $v\in S$: $K_v(q)=\rho(v)q+\lambda v=\lambda v\in S$ by Step~3,
			which does not change $q_Y$.
		\end{itemize}
		Thus $F$ is a non-constant invariant polynomial, contradicting
		Lemma~\ref{lem:obstructions}(d).
	\end{proof}
	
	\subsection{The case \texorpdfstring{$n=3$}{n = 3}}\label{ssec:n3}
	
	Here $S^*\simeq\Lambda^2S$; fix a volume form $\Omega$ on $S$.
	
	\begin{pro}\label{prop:n3}
		The module $E=(S\otimes M)\oplus(S^*\otimes M^*)$, $\dim M=2$, with
		$B(u+\alpha,u'+\alpha')=\langle\alpha,u'\rangle+\langle\alpha',u\rangle$,
		cannot occur for $n=3$.
	\end{pro}
	\begin{proof}
		\emph{Step 1.} $E^{\mathfrak{s}}=0$ and $\Hom_{\mathfrak{s}}(S,E)\simeq M$,
		so $c(t)=0$ and $c(v)=v\otimes m$; $m\neq0$ by
		Lemma~\ref{lem:obstructions}(a).
		
		\emph{Step 2: the form of $\rho$.} A charge count (charges mod $3$) shows
		that the only potentially nonzero block of $\rho(v)$ is
		$S\otimes M\to S^*\otimes M^*$: adding the charge $1$ of $v$ to
		the source charges $1,-1$ gives $-1,0$ modulo $3$, respectively,
		and no constituent of charge $0$ occurs. Since
		$S\otimes S=\Sym^2S\oplus\Lambda^2S$ and $\Lambda^2S\simeq S^*$,
		this block is given by
		\[
		\rho(v)(w\otimes u)=\Omega(v,w,\cdot)\otimes C(u),\qquad C:M\to M^*,
		\]
		and skew-symmetry of $\rho(v)$ means that $C$ is symmetric: pairing
		with $w'\otimes u'$ and adding the transposed term gives
		$\Omega(v,w,w')\bigl(C(u)(u')-C(u')(u)\bigr)=0$ for all arguments. Since $\rho(t)$ commutes with $\rho(\mathfrak{s})$ there is
		$T\in\operatorname{End}(M)$ with
		$\rho(t)=\mathrm{diag}(I_S\otimes T,\,-I_{S^*}\otimes T^*)$.
		
		\emph{Step 3: relations.} The cocycle identity for $v,w\in S$ gives
		$2\,\Omega(v,w,\cdot)\otimes C(m)=0$, so $C(m)=0$. For $t,v$ it gives
		$c(v)=\rho(t)c(v)$, i.e.\ $Tm=m$.
		
		\emph{Step 4: the polynomial.} Pick $0\neq\ell\in M^*$ with $\ell(m)=0$.
		Since $Tm=m$, $T^*\ell\in\C\ell$, say $T^*\ell=\mu\ell$; and $\mu$ is an
		eigenvalue of $T$, so there is $0\neq r\in M$ with $Tr=\mu r$. Since $C$ is
		symmetric with $C(m)=0$ on the plane $M$, $C=\kappa\,\ell\otimes\ell$ for
		some $\kappa$. For $q=(u,\alpha)$ put
		$u_\ell=(I_S\otimes\ell)u\in S$, $\alpha_r=(I_{S^*}\otimes r)\alpha\in S^*$
		and
		\[
		F(q)=\alpha_r(u_\ell).
		\]
		It is nonconstant: the two contractions onto $S$ and $S^*$ are
		surjective because $\ell,r\neq0$, and their inputs can be chosen
		independently. In particular, some $q$ has $F(q)\neq0$, whereas $F(0)=0$.
		\begin{itemize}
			\item $\mathfrak{s}$: $F$ is invariant (contraction of $S$ and $S^*$).
			\item $t$: $\rho(t)$ multiplies $u_\ell$ by $\mu$ and $\alpha_r$ by
			$-\mu$, and $c(t)=0$; so $F$ is invariant.
			\item $v\in S$: $K_v(q)=\rho(v)q+v\otimes m$. The variation of
			$u_\ell$ is $\ell(m)v=0$. The variation of $\alpha_r$ is
			$\kappa\,\ell(r)\,\Omega(v,u_\ell,\cdot)$. Hence
			$K_v(F)=\kappa\,\ell(r)\,\Omega(v,u_\ell,u_\ell)=0$.
		\end{itemize}
		So $F$ is a non-constant invariant polynomial, contradicting
		Lemma~\ref{lem:obstructions}(d).
	\end{proof}
	
	\subsection{The case \texorpdfstring{$n=2$}{n = 2}}\label{ssec:n2}
	
	Let $D_k=\Sym^k(\C^2)$, so $S=D_1$. The orthogonal $\mathfrak{sl}_2$-modules of
	dimension six are (odd $D_k$ are symplectic and need even multiplicity)
	\[
	D_0^{\oplus6},\quad D_2\oplus D_0^{\oplus3},\quad D_2^{\oplus2},\quad
	D_4\oplus D_0,\quad D_1^{\oplus2}\oplus D_0^{\oplus2}.
	\]
	Indeed, $D_k$ has dimension $k+1$; for odd $k$ the least admissible
	multiplicity is two, so only $D_1$ can occur among the odd modules in
	dimension six. The even modules have dimensions $1,3,5$ within this
	bound, and the partitions of six by these dimensions give the first
	four cases. In the first four, all charges are $0$ in $\mathbb{Z}/2$ and
	Lemma~\ref{lem:charges} applies. It remains to treat the last one.
	
	\begin{pro}\label{prop:n2}
		The module $E=(S\otimes M)\oplus T$ with $\dim M=\dim T=2$ and
		$B=(\varepsilon\otimes\eta)\oplus h$ cannot occur for $n=2$. Here
		$\varepsilon,\eta$ are non-degenerate alternating forms on $S,M$ and $h$ is
		a non-degenerate symmetric form on $T$.
	\end{pro}
	\begin{proof}
		\emph{Step 1: the form of $\rho$ and $c$.} A charge count shows that the
		only non-zero blocks of $\rho(v)$ are $T\to S\otimes M$ and
		$S\otimes M\to T$. By equivariance and skew-symmetry there is
		$f:T\to M$ with
		\[
		\rho(v)z=v\otimes f(z),\qquad
		\rho(v)(w\otimes m)=-\varepsilon(v,w)\,f^\dagger(m),
		\]
		where $h(z,f^\dagger(m))=\eta(f(z),m)$. Also $c(v)=v\otimes m_0$ for some
		$m_0\in M$.
		
		\emph{Step 2: relations.} Evaluating the relation
		$[\rho(v),\rho(w)]=0$ on $z\in T$ gives
		\[
		-2\varepsilon(v,w)f^\dagger f(z)=0.
		\]
		Taking $v,w$ with $\varepsilon(v,w)\neq0$ yields $f^\dagger f=0$.
		Similarly, the cocycle identity gives
		\[
		0=\rho(v)c(w)-\rho(w)c(v)=-2\varepsilon(v,w)f^\dagger(m_0),
		\]
		so $f^\dagger(m_0)=0$. The first relation says that $\operatorname{Im}f$ is
		isotropic for $\eta$, so $\operatorname{rank}f\leq1$.
		If $f\neq0$, choose $m_1$ spanning $\operatorname{Im}f$. Since
		$f^\dagger(m_0)=0$, we have $m_0\in(\operatorname{Im}f)^{\perp_\eta}
		=\C m_1$. If $f=0$, choose $m_1\neq0$ spanning $\C m_0$ when $m_0\neq0$,
		and choose any nonzero $m_1$ when $m_0=0$. In either case, complete $m_1$
		to a symplectic basis $(m_1,m_2)$ of $M$. Then
		$\operatorname{Im}f\subseteq\C m_1$ and $m_0\in\C m_1$.
		
		\emph{Step 3: the contradiction.} Write $p=x\otimes m_1+y\otimes m_2+z$.
		For $X\in\mathfrak{s}$, $b(X)=Xx\otimes m_1+Xy\otimes m_2$; injectivity of
		$b|_{\mathfrak{s}}$ forces $x,y$ to be linearly independent (otherwise a
		nonzero $X$ kills both). As $f^\dagger(m_1)=0$, for $v\in S$
		\[
		b(v)=c(v)+\rho(v)p=\mu\,v\otimes m_1-\varepsilon(v,y)\,f^\dagger(m_2),
		\]
		where $\mu$ is a scalar independent of $v$ ($m_0+f(z)\in\C m_1$). Let
		$X_0\in\mathfrak{sl}(2,\C)$ with $X_0x=y$, $X_0y=0$. Then
		$b(X_0)=y\otimes m_1$ and $b(y)=\mu\,y\otimes m_1$, so
		$b(y-\mu X_0)=0$ with $y-\mu X_0\neq0$, contradicting injectivity.
	\end{proof}
	

\end{document}